\ifdefined\XeTeXversion\else\ifdefined\pdfoutput\pdfoutput=1\fi\fi
\documentclass[11pt]{amsart}
\usepackage[margin=1.1in]{geometry}
\usepackage{amsmath,amssymb,amsthm,mathtools}
\usepackage{enumitem,booktabs,array,microtype}
\usepackage{xcolor}
\usepackage{tikz}
\usetikzlibrary{arrows.meta}

\definecolor{toricInk}{HTML}{162B47}
\definecolor{toricLevel}{HTML}{B44319}
\definecolor{toricLine}{HTML}{5F829A}
\definecolor{toricTeal}{HTML}{146D70}
\definecolor{toricAxis}{HTML}{455D72}
\definecolor{toricFill}{HTML}{F0F6FA}
\tikzset{toric diagram/.style={font=\small,text=toricInk,line cap=round,line join=round},
  chart boundary/.style={draw=toricInk,line width=.82pt},
  level line/.style={draw=toricLine,line width=.64pt},
  line extension/.style={draw=toricLine!82,dash pattern=on 2.6pt off 2.3pt,line width=.55pt},
  chosen level/.style={draw=toricLevel,line width=1.25pt},
  xi edge/.style={draw=toricInk,line width=1.05pt},
  eta edge/.style={draw=toricTeal,line width=1.05pt},
  level label/.style={inner sep=1.1pt,fill=toricFill},
  tangent arrow/.style={chosen level,-{Stealth[length=6.5pt,width=5.1pt]}},
  toric point/.style={circle,fill=toricInk,inner sep=1.45pt}}

\usepackage[colorlinks=true,linkcolor=blue!45!black,citecolor=blue!45!black,urlcolor=blue!45!black]{hyperref}
\setlist[enumerate]{label=(\roman*),leftmargin=*,itemsep=4pt,topsep=4pt}
\newtheorem{theorem}{Theorem}[section]
\newtheorem{proposition}[theorem]{Proposition}
\newtheorem{lemma}[theorem]{Lemma}
\newtheorem{corollary}[theorem]{Corollary}
\theoremstyle{remark}
\newtheorem{remark}[theorem]{Remark}
\numberwithin{equation}{section}
\newcommand{\R}{\mathbb R}
\newcommand{\C}{\mathbb C}
\newcommand{\Ric}{\mathrm{Ric}}
\newcommand{\Hess}{\operatorname{Hess}}
\newcommand{\Isom}{\operatorname{Isom}}
\newcommand{\dd}{\mathop{}\!d}

\newtheorem{example}[theorem]{Example}
\newcommand{\id}{\mathrm{Id}}
\newcommand{\tr}{\operatorname{tr}}

\theoremstyle{plain}
\newtheorem{conjecture}[theorem]{Conjecture}
\newtheorem{question}[theorem]{Question}
\newtheorem*{theoremA}{Theorem A}
\newtheorem*{theoremB}{Theorem B}
\newtheorem*{theoremC}{Theorem C}
\newtheorem*{theoremD}{Theorem D}
\makeatletter
\newcommand{\mainlabel}[2]{\phantomsection\protected@edef\@currentlabel{#1}\label{#2}}
\makeatother
\newcommand{\CP}{\mathbb{CP}}
\renewcommand{\div}{\operatorname{div}}
\hypersetup{hypertexnames=false,pdfauthor={Hung Tran},
 pdftitle={Toric conformally Kahler shrinkers in dimension four}}
\title[Toric conformally K\"ahler shrinkers]{Toric conformally K\"ahler shrinkers in dimension four}

\author{Hung Tran}
\address{Department of Mathematics and Statistics, Texas Tech University, Lubbock, TX 79409, USA}
\email{hung.tran@ttu.edu}
\date{\today}

\begin{document}

\begin{abstract}
We show that a complete non-rigid gradient shrinking Ricci soliton $(M^4,g,f)$ with an effective isometric two-torus action is K\"ahler whenever it is conformal to a K\"ahler metric $k=\sigma^2g$. If $\sigma$ is non-constant, the torus action extends to an isometric $U(2)$-action, and $g$ is Koiso--Cao or Feldman--Ilmanen--Knopf up to scaling. The key step is that, in moment coordinates, the regular level curves of $f$ lie on parallel lines or on lines through a common point. In the parallel case, $\dd f\wedge\dd\sigma=0$ and this condition alone gives the classification without any symmetry assumption. The remaining case, called pencil type, is excluded by comparing smoothness conditions at different fixed points. Locally, near a single fixed point, pencils do occur. On weighted blow-ups of $\C^2$ with unequal coprime weights, we also construct explicit complete toric K\"ahler shrinkers of pencil type.
\end{abstract}

\maketitle
\section{Introduction}\label{sec:intro}

A gradient Ricci soliton (GRS) is a Riemannian manifold $(M,g)$ equipped with a smooth function $f$ such that, for a constant $\lambda$,
\begin{equation}\label{eq:soliton}
\Ric_g+\Hess_g f=\lambda g .
\end{equation}
It is called shrinking, steady, or expanding if $\lambda>0$, $\lambda=0$, or $\lambda<0$, respectively. Solitons are self-similar solutions of R.~S.~Hamilton's Ricci flow and model its singularities \cite{Hamilton82,Hamilton95,Perelman02}. See also \cite{CaoSurvey,CaoTranSurvey} and the references therein.

In this paper, we study gradient shrinking Ricci solitons (GSRS) in dimension four. Following P.~Petersen and W.~Wylie \cite{PW}, a GSRS is \emph{rigid} if it is a quotient of the product of an Einstein manifold and a Gaussian shrinker (allowing either factor to be a point). On a closed manifold, every Ricci soliton is gradient \cite{Perelman02} and rigidity is equivalent to being Einstein. Up to isometry and scaling, the only closed non-rigid K\"ahler GSRS in dimension four are the Koiso--Cao and Wang--Zhu solitons on the blow-ups of $\CP^2$ at one and two points, respectively \cite{Cao96,Koiso,Tian90,TZ1,TZ2,WangZhu}. Dropping the K\"ahler assumption, G.~Tian asked whether any other closed examples exist \cite[\S1]{Maschler08}, motivating the following conjecture.

\begin{conjecture}\label{conj:four}
	Every closed non-rigid GSRS of real dimension four is K\"ahler with respect to some complex structure.
\end{conjecture}
\begin{remark}
The dimension restriction is essential. T.~Buttsworth and H.~Wood \cite{BW} constructed a closed, locally irreducible, non-Einstein GSRS in dimension eight that is nowhere locally K\"ahler, answering the unrestricted question of Tian and H.-D.~Cao \cite[Question~9.1]{DerdRS}.
\end{remark}

In dimension four, we follow G.~Maschler \cite[\S1]{Maschler08} in testing Conjecture~\ref{conj:four} via metrics of the form $g=\sigma^{-2}k$, where $\sigma>0$ and $k$ is K\"ahler for a complex structure $J$. By C.~LeBrun's classification \cite[Theorem~A]{LeBrunHerm}, the only closed Einstein metrics of this type with $\sigma$ non-constant are, up to scaling, the Page and Chen--LeBrun--Weber metrics on the same blow-ups of $\CP^2$ \cite{CLW,Page}. The classification of complete non-rigid K\"ahler GSRS \cite{CCD,CDS,LiWang,Tian90,TZ1,TZ2} adds two non-compact examples to Koiso--Cao and Wang--Zhu. These are the soliton of M.~Feldman, T.~Ilmanen, and D.~Knopf (FIK) on the blow-up of $\C^2$ at the origin \cite{FIK} and that of R.~H.~Bamler, C.~Cifarelli, R.~J.~Conlon, and A.~Deruelle (BCCD) on the blow-up of $\CP^1\times\C$ at a point \cite{BCCD}.

All four solitons are toric, that is, they admit an effective isometric $T^2$-action. Koiso--Cao and FIK share two further properties. Each is conformally K\"ahler with $\sigma$ non-constant for a complex structure of opposite orientation \cite{Maschler08}, \cite[\S26, (53)--(54)]{DerdRS}, \cite[discussion following Proposition~3.4]{DRT}. In each case the action extends to a cohomogeneity one action of $U(2)$ \cite{Cao96,FIK,Koiso}. Up to isometry and scaling, these are the only complete simply connected non-rigid GSRS of cohomogeneity one in dimension four \cite[Theorem~1.1]{DengWang}, \cite[Theorem~B and Remark~3]{DRT}. We show that a non-constant conformal factor forces this symmetry enhancement. Together with the classifications above, this gives the following.

\begin{theoremA}\mainlabel{A}{thm:A}
Let $(M^4,g,f)$ be a complete non-rigid GSRS admitting an effective isometric $T^2$-action. Suppose that $g=\sigma^{-2}k$, where $k$ is K\"ahler with respect to $J$. Then $g$ is K\"ahler with respect to some complex structure. Up to isometry and scaling, the complete list is given by
\[
\begin{array}{lcc}
\toprule
&\sigma\ \text{constant}&\sigma\ \text{non-constant}\\
\midrule
\text{Compact}&\text{Koiso--Cao, Wang--Zhu}&\text{Koiso--Cao}\\
\text{Non-compact}&\text{FIK, BCCD}&\text{FIK}\\
\bottomrule
\end{array}
\]
If $\sigma$ is non-constant, then the identity component $\Isom_0(M,g)$ of the isometry group is isomorphic to $U(2)$ and acts with cohomogeneity one. In this case, $J$ induces the orientation opposite to the K\"ahler orientation of $g$.
\end{theoremA}
\begin{remark}
Theorem~\ref{thm:A} proves Conjecture~\ref{conj:four} for toric conformally K\"ahler metrics. M.~Li and S.~Sun \cite[Question~10.2]{LiSun} asked whether a closed simply connected toric GSRS in dimension four can be neither Einstein nor K\"ahler. Theorem~\ref{thm:A} rules this out in the conformally K\"ahler case.
\end{remark}
\begin{remark}
Only $g$ is assumed complete. In the non-compact case, completeness of $k$ forces $\sigma$ to be constant. For Wang--Zhu and BCCD, $k$ is unique up to scaling and $J$ up to sign (Corollary~\ref{cor:both}).
\end{remark}
\begin{remark}
The shrinking assumption, completeness of $g$, and smoothness of $M$ are each essential for the symmetry enhancement in Theorem~\ref{thm:A}. Among the complete steady K\"ahler GRS on $\C^2$ constructed by V.~Apostolov and C.~Cifarelli \cite[Corollary~1.5]{AC}, the non-Ricci-flat members are conformally K\"ahler with $\sigma$ non-constant, yet $\Isom_0(M,g)=T^2$ (Example~\ref{ex:taubnut}). The same holds for a smooth incomplete shrinker with positive Ricci curvature (Subsection~\ref{ss:vertex}) and for complete shrinkers on weighted blow-ups of $\C^2$, even with a single orbifold point (Theorem~\ref{thm:D}).
\end{remark}

To prove Theorem~\ref{thm:A}, it remains to treat the case of non-constant $\sigma$. As in \cite{RT,TranLarge,TranJGA,TranToric,TranSteady}, we study a regular level hypersurface of $f$. A principal $T^2$-orbit has codimension one in it, leaving one direction in which $|df|_g^2$ could vary. For Koiso--Cao and FIK, each connected component of a regular level is a $U(2)$-orbit. Thus, $f$ is \emph{leafwise transnormal}, that is, $|df|_g^2$ is constant on each such component \cite{DRT,RT}. Conversely, this property characterizes Koiso--Cao and FIK among complete non-rigid conformally K\"ahler GSRS in dimension four (Proposition~\ref{prop:leafwise}).

To establish this property, we first study the variation of $\sigma$ along the levels of $f$. The torus preserves $f,\sigma,k,J$ and acts on $(M,\omega_k)$ by Hamiltonian isometries, where $\omega_k$ is the K\"ahler form of $k$ (Section~\ref{sec:prelim}).
Our toric analysis is similar in spirit to the work of B.~Firester and R.~Tsiamis \cite{FT} on Ricci solitons conformal to products of surfaces. They derived the Monge--Amp\`ere equation $\det D^2\sigma=0$ in moment coordinates, allowing a general soliton vector field, and classified the solitons when $\sigma$ is homogeneous of degree one \cite[(2.26) and Theorem~1.1]{FT}.

In our setting, this homogeneity follows whenever $\sigma$ varies along a connected regular level curve of $f$. Indeed, for any toric K\"ahler metric $k$, the $J$-anti-invariant part of \eqref{eq:soliton} gives
\[
D^2(\sigma f)=(f-2)D^2\sigma,
\]
where $D$ is the flat connection of the moment plane. By Theorem~\ref{thm:lines}, either $f$ and $\sigma$ depend on one affine function and the level lines are parallel, or the lines form a \emph{pencil} through a point $c$. In the latter case, $f$ is constant along rays from $c$ and $\sigma$ is homogeneous of degree one about $c$.

In the parallel case, $f$ and $\sigma$ are \emph{aligned}, that is, $\dd f\wedge\dd\sigma=0$. In Section~\ref{sec:levels}, we deduce leafwise transnormality from alignment without any symmetry assumption.

\begin{theoremB}\mainlabel{B}{thm:B}
	Let $(M^4,g,f)$ be a GRS with $\lambda\ne0$ and $g=\sigma^{-2}k$ for a K\"ahler metric $k$. Suppose that $f$ and $\sigma$ are non-constant. If they are aligned on a non-empty open set, then $f$ is leafwise transnormal on $M$. Near each regular point of $f$, the potential is isoparametric for $g$ and $k$ is of Calabi type over a surface of constant Gauss curvature, including the product case.

	Moreover, if $g$ is not locally conformally flat, then
	\[
	\dd f\wedge\dd\sigma=0
	\quad\Longleftrightarrow\quad
	\dd|df|_g^2\wedge\dd f=0 .
	\]
\end{theoremB}

\begin{remark}
Only the reverse implication, due to Ribeiro and the author \cite[Corollary~1.1]{RT}, requires that $g$ not be locally conformally flat. For the forward implication, Maschler's change of variable \cite[Proposition~6.1]{Maschler} gives a Killing potential $z=z(f)$ for $k$. The proof of \cite[Theorem~6.2]{Maschler} treats the case in which the coefficient $\alpha$ in \eqref{eq:rh} is non-constant. If $\alpha$ is constant, $k$ is itself a K\"ahler--Ricci soliton and $f$ is affine in $z$ (Remark~\ref{rem:maschler}). Affine dependence alone does not give leafwise transnormality. On Wang--Zhu, for instance, one can take $z=f$, yet $|df|_g^2$ varies along a regular level \cite[Theorem~E]{DP}. We use Hamilton's identity to show that if $f$ is non-constant and affine in $z$, then $\sigma$ is constant (Proposition~\ref{prop:common}).
\end{remark}

It remains to study the pencil case. In Section~\ref{sec:vertex}, we prove the following local result.

\begin{theoremC}\mainlabel{C}{thm:C}
Let $g=\sigma^{-2}k$ be a toric conformally K\"ahler GRS of real dimension four on a connected moment domain. Suppose that $\lambda\ne0$, $f$ is non-constant, and the soliton is of pencil type. Then at least one of the following holds.
\begin{enumerate}
\item The functions $\sigma$ and $\sigma f$ are independent affine functions of the moment coordinates, $\Ric_g$ is $J$-invariant, and $g$ is an orthotoric K\"ahler soliton for the opposite orientation.
\item The potential $f$ is leafwise transnormal, and $g$ is locally conformally flat.
\end{enumerate}
\end{theoremC}

Here, a toric K\"ahler surface is called \emph{orthotoric} if its moment coordinates are, up to an affine change, $\xi+\eta$ and $\xi\eta$ for two functions $\xi,\eta$ with orthogonal gradients \cite{ACGH}. If $|df|_g^2$ is constant along each ray, (ii) follows from \cite[Theorem~1.2]{RT}. Otherwise, we use a compatibility argument as in \cite[\S5]{FT}. With $f$ distinguishing nearby rays and $y$ a coordinate along each ray, we compare the mixed derivatives of $|dy|_k^2/|df|_k^2$ to show that $\sigma$ and $\sigma f$ are affine. This gives two pencils of lines which are orthogonal for $k$. The opposite K\"ahler structure then follows from K\"ahler geometry alone (Lemma~\ref{lem:opposite}). Finally, the soliton equation reduces to two linear ordinary differential equations, as in the work of E.~Legendre and C.~W.~T\o nnesen-Friedman \cite{LTF}.

In Section~\ref{sec:compact}, we exclude the pencil case for complete non-rigid GSRS. Analyticity and Proposition~\ref{prop:action} rule out (ii) in Theorem~\ref{thm:C}. In (i), since $\xi+\eta=2f$ and $f$ is proper and bounded below, the separated equations give a rectangle with at least two finite corners (Lemma~\ref{lem:ranges}). The smoothness conditions at the corners are incompatible if $M$ is compact and contradict non-negativity of the scalar curvature otherwise (Proposition~\ref{prop:exclude}). When $\sigma$ is non-constant, the $J$-invariance of $\Ric_g$, studied by F.~T.-H.~Fong \cite{Fong}, already forces the same symmetry enhancement without any a priori symmetry assumption. It is equivalent to alignment, leafwise transnormality of $f$, and even the existence of two linearly independent commuting germs of Killing fields at a point (Corollary~\ref{cor:equiv}).

The argument in Section~\ref{sec:compact} compares different fixed points. At a single smooth fixed point, both alternatives of Theorem~\ref{thm:C} can occur for the same vertex data, as we show in Section~\ref{sec:model}. In general, the two coordinates of the center of the pencil, the derivative of $f$ with respect to the slope of the rays, and $\lambda$ determine the normalized germ at a labeled vertex (Theorem~\ref{thm:vertex}). In one exceptional case, there are exactly two germs, one orthotoric and the other rotationally symmetric, unless they coincide in a flat Gaussian (Theorem~\ref{thm:twogerms}). In the other, we obtain a one-parameter family of pairwise non-isometric steady germs (Proposition~\ref{prop:steadyfamily}).

To pass from one fixed point to two, we must relate the normals at the two ends of a compact edge. Allowing finite local groups at the vertices relaxes this lattice condition. We use this freedom to construct complete shrinkers for which the pencil persists.

\begin{theoremD}\mainlabel{D}{thm:D}
Let $w_1<w_2$ be coprime positive integers. The weighted blow-up of $\C^2$ at the origin with weights $(w_1,w_2)$ carries an explicit complete non-rigid orthotoric K\"ahler GSRS $(g,f)$. For the opposite orientation, $g=\sigma^{-2}k$ with $k$ K\"ahler and $\sigma$ non-constant. The soliton is of pencil type in the moment coordinates of $k$, and $\Isom_0(M,g)\cong T^2$.
\end{theoremD}
\begin{remark}
	The polyhedron is simple and rational with strongly convex recession cone, so \cite[Theorem~2.16]{CHTX} gives existence for the real Monge--Amp\`ere equation. Our profiles exhibit the opposite K\"ahler structure and the pencil. By \cite[Theorem~1.1]{LiZhang}, the $T^2$-invariant K\"ahler GSRS with bounded scalar curvature on this complex orbifold is unique up to scaling and equivariant biholomorphism.
\end{remark}
\begin{remark}
On the ordinary blow-up, $f$ and $\sigma$ are aligned for FIK and the torus action extends to $U(2)$. Changing the weights from $(1,1)$ to $(1,2)$ introduces a single $A_1$ singularity. The shrinker is still K\"ahler, but the symmetry enhancement fails.
\end{remark}
\section{Preliminaries}\label{sec:prelim}

Throughout, $\lambda\in\R$ is arbitrary, $M$ is connected and, unless otherwise stated, $\dim_{\R}M=4$. We write $\Delta=\tr\nabla^2$ and $S$ for the scalar curvature of $g$. Recall \cite{CaoSurvey,Hamilton95}, for some constant $C_0$,
\begin{equation}\label{eq:ham}
S+\Delta_g f=4\lambda,\qquad
S+|df|_g^2-2\lambda f=C_0.
\end{equation}

\subsection{Conformally K\"ahler GRS}
Let $g=\sigma^{-2}k$ with $\sigma>0$ and $(k,J)$ K\"ahler, and let $\omega_k=k(J\cdot,\cdot)$ be the K\"ahler form of $k$. Put $Y=\sigma e^{f/2}$ and $\tau=\sigma f$. For a symmetric two-tensor $T$, write $T^\pm=\tfrac12(T\pm T(J\cdot,J\cdot))$. Recall that $z$ is a Killing potential for $k$ if $J\nabla_k z$ is Killing, or equivalently, $(\Hess_k z)^-=0$.

\begin{lemma}\label{lem:conformal}
The soliton equation \eqref{eq:soliton} is equivalent to
\begin{equation}\label{eq:conformal}
\Ric_k+2Y^{-1}\Hess_k Y-\tfrac12\dd f\otimes\dd f+\Phi k=0,
\qquad
\Phi=\Delta_k\log\sigma
-2\langle\dd\log Y,\dd\log\sigma\rangle_k-\frac{\lambda}{\sigma^2}.
\end{equation}
Its $J$-anti-invariant part gives the equivalent identities
\begin{equation}\label{eq:two}
(\Hess_k Y)^-=\tfrac14Y(\dd f\otimes\dd f)^-,\qquad
(\Hess_k\tau)^-=(f-2)(\Hess_k\sigma)^- .
\end{equation}
Furthermore, $\Ric_g$ is $J$-invariant if and only if $\sigma$ is a Killing potential for $k$. In this case, $\tau$ is also a Killing potential.
\end{lemma}

\begin{proof}
Put $\alpha\odot\beta=\alpha\otimes\beta+\beta\otimes\alpha$. By the conformal change formulas \cite[1.159]{Besse},
\begin{align*}
\Ric_g&=\Ric_k+2\sigma^{-1}\Hess_k\sigma+
\big(\sigma^{-1}\Delta_k\sigma-3\sigma^{-2}|d\sigma|_k^2\big)k,\\
\Hess_g f&=\Hess_k f+\sigma^{-1}\dd\sigma\odot\dd f
-\sigma^{-1}\langle\dd\sigma,\dd f\rangle_k\,k .
\end{align*}
Since $k$ is K\"ahler, both $\Ric_k$ and $k$ are $J$-invariant. Taking the $J$-anti-invariant parts of these formulas, we obtain
\begin{align*}
(\Ric_g)^-&=2\sigma^{-1}(\Hess_k\sigma)^-,\\
(\Hess_g f)^-&=(\Hess_k f)^-+\sigma^{-1}(\dd\sigma\odot\dd f)^- .
\end{align*}
In particular, $\Ric_g$ is $J$-invariant if and only if $\sigma$ is a Killing potential for $k$.

Since $g$ is also $J$-invariant, the anti-invariant part of \eqref{eq:soliton}, multiplied by $\sigma$, gives
\[
\sigma(\Hess_k f)^-+(\dd\sigma\odot\dd f)^-
=-2(\Hess_k\sigma)^- .
\]
Thus, by the product rule for $\tau=\sigma f$,
\begin{align*}
(\Hess_k\tau)^-
&=f(\Hess_k\sigma)^-+\sigma(\Hess_k f)^-+(\dd\sigma\odot\dd f)^-\\
&=(f-2)(\Hess_k\sigma)^- .
\end{align*}
This proves the second identity in \eqref{eq:two} and shows that $\tau$ is a Killing potential whenever $\sigma$ is.

To obtain \eqref{eq:conformal}, we use the product rule for $Y=\sigma e^{f/2}$ to write
\[
2\sigma^{-1}\Hess_k\sigma+\Hess_k f+\sigma^{-1}\dd\sigma\odot\dd f
=2Y^{-1}\Hess_k Y-\tfrac12\dd f\otimes\dd f .
\]
Substituting the conformal change formulas into \eqref{eq:soliton} and using $\dd\log Y=\dd\log\sigma+\tfrac12\dd f$ yields \eqref{eq:conformal}. Its $J$-anti-invariant part gives the first identity in \eqref{eq:two}.
\end{proof}

We recall the change of variable from \cite[Proposition~6.1 and (6-4)]{Maschler}, including the argument to account for possible critical points of $Y$.

\begin{lemma}\label{lem:reparam}
Suppose that $\dd f\wedge\dd\sigma=0$. Near each regular point of $f$, there is a Killing potential $z=z(f)$ for $k$ with $\dd z\ne0$.
\end{lemma}
\begin{proof}
Near a regular point of $f$, we can write $\sigma$, and hence $Y=\sigma e^{f/2}$, as functions of $f$. Applying the chain rule for the Hessian to $Y=Y(f)$ in the first identity of \eqref{eq:two} yields
\[
Y_f(\Hess_k f)^-+(Y_{ff}-Y/4)(\dd f\otimes\dd f)^-=0 .
\]
Since $(\dd f\otimes\dd f)^-\ne0$, at any zero of $Y_f$ we have $Y_{ff}=Y/4>0$. Thus, the zeros of $Y_f$ are simple and the quotient below extends smoothly across them. Choose a solution with $z_f>0$ of
\[
\frac{z_{ff}}{z_f}=\frac{Y_{ff}-Y/4}{Y_f}.
\]
It follows that $(\Hess_k z)^-=0$ wherever $Y_f\ne0$ and hence everywhere by continuity. Moreover, $J\nabla_k z$ is tangent to the level sets of $f$. Thus, it preserves $\sigma$ and is Killing for $g$ as well.
\end{proof}

For any Killing potential $z$ on a K\"ahler manifold, we have \cite[(5.4)]{DM}
\begin{equation}\label{eq:killing}
\dd\Delta_k z=-2\,\Ric_k(\nabla_k z,\cdot).
\end{equation}
Indeed, for the rough Laplacian $\tr_k\nabla^2$, the Laplacian of $\nabla_k z$ is $\nabla_k\Delta_k z+\Ric_k^\sharp(\nabla_k z)$, whereas that of the Killing field $J\nabla_k z$ is $-\Ric_k^\sharp(J\nabla_k z)$. Since $\nabla_k J=0$ and $\Ric_k$ is $J$-invariant, comparing the two expressions gives \eqref{eq:killing}.

The following lemma allows us to extend identities obtained near regular points of $f$.

\begin{lemma}\label{lem:analytic}
The metrics $g,k$, the complex structure $J$, and the functions $f,\sigma$ are real analytic in a common analytic structure.
\end{lemma}

\begin{proof}
By \cite[Corollary~1.3 and the discussion following it]{Kotschwar}, $g$ and $\nabla_g f$ are locally real analytic, and hence so is $f$. With the complex orientation, the K\"ahler form $\omega_k$ is self-dual for $k$ and hence for $g$ by conformal invariance of the Hodge star on two-forms. Being closed, it is $g$-harmonic and therefore analytic by elliptic regularity \cite{MorreyNirenberg}. The result follows from $|\omega_k|_g^2=2\sigma^4$, $k=\sigma^2g$, and $k(J\cdot,\cdot)=\omega_k$. The same argument applies on a uniformizing chart.
\end{proof}

\subsection{Symmetries and leafwise transnormal potentials}\label{ss:symmetries}
On a complete non-compact GSRS, $f$ is proper and bounded below \cite[Theorem~1.1]{CaoZhou} and $S\ge0$ by \cite[Corollary~2.5]{BLChen}. In dimension four, local reducibility implies rigidity by the de Rham splitting theorem and the classification of shrinkers in dimensions at most three \cite[\S6.4]{DRT}.

\begin{proposition}\label{prop:action}
Let $(M^4,g,f)$ be a complete non-rigid GSRS with $g=\sigma^{-2}k$ as above. Then $\Isom(M,g)$ is compact and preserves $f$. Its identity component preserves $\sigma$, $k$, and $J$. The action of every torus in this component on $(M,\omega_k)$ is Hamiltonian. Moreover, neither half $W^\pm$ of the Weyl tensor of $g$ vanishes identically. For each orientation, there is at most one such $J$ up to sign and one such $k$ up to scaling.

\end{proposition}

\begin{proof}
For $\varphi\in\Isom(M,g)$, \eqref{eq:soliton} gives $\Hess_g(f\circ\varphi-f)=0$. The parallel gradient of the difference vanishes by compactness or local irreducibility. As the two functions have the same minimum, $f\circ\varphi=f$. At a minimum point $p$, the orbit map $\varphi\mapsto\varphi(p)$ is proper with image in the compact minimum set. Thus, $\Isom(M,g)$ is compact.

In dimension four, the vanishing of either half of the Weyl tensor would make $g$ Bach-flat and hence rigid by \cite[Theorem~1.1]{CaoChen} (see also \cite[Corollary~6.6]{CaoTranWeyl}). Orient $M$ by $J$. On the non-empty open set where $W^+\ne0$, conformal invariance and the K\"ahler formula for $W^+$ \cite{AG,Besse} show that $\omega_k$ spans its simple eigenspace. Normalizing to $g$-length $\sqrt{2}$ recovers $g(J\cdot,\cdot)$ up to sign. Thus, $J$ is determined up to sign locally and hence globally by Lemma~\ref{lem:analytic}. For fixed $J$, any other K\"ahler form $v\omega_k$ in the conformal class satisfies $\dd v\wedge\omega_k=0$, so $v$ is constant.

Thus, $\Isom_0(M,g)$ preserves $J$ by connectedness. The factors by which it scales $k$ give a continuous homomorphism to $\R_{>0}$, necessarily trivial by compactness. Hence, it preserves $k$ and $\sigma$. On a closed manifold one can also see this directly. For $\varphi\in\Isom_0(M,g)$, the cohomologous $g$-harmonic forms $\varphi^*\omega_k$ and $\omega_k$ coincide, and $\omega_k$ determines $\sigma,k,J$ as in Lemma~\ref{lem:analytic}.

Finally, $\pi_1(M)$ is finite by \cite[Theorem~1.1]{Wylie}, so $H^1(M,\R)=0$. Thus, for each infinitesimal torus generator $X$, the closed form $\iota_X\omega_k$ is exact. Averaging the resulting Hamiltonians over the torus gives an invariant moment map.
\end{proof}

Let $\widetilde M$ be the universal Riemannian cover of a complete non-rigid GSRS as in Proposition~\ref{prop:action}. By Lemma~\ref{lem:analytic}, $\widetilde M$ is real analytic. Each germ of a Killing field at $p\in M$ lifts to a germ at any chosen $\widetilde p$ over $p$. Since $\widetilde M$ is simply connected, the lift extends uniquely to a global Killing field on $\widetilde M$ by \cite{Nomizu}. Uniqueness implies that the extension preserves Lie brackets. By \cite{Wylie}, the covering degree $N$ is finite and $b_1(M)=0$. If $M$ is closed, then $[\omega_k]\ne0$ gives $b_2(M)\ge1$ and hence
\begin{equation}\label{eq:cover}
\chi(\widetilde M)=N\,\chi(M)=N\,(2+b_2(M))\ge3N .
\end{equation}

We deduce the following characterization from \cite{DengWang,DRT,RT}.

\begin{proposition}\label{prop:leafwise}
Let $(M^4,g,f)$ be a complete non-rigid conformally K\"ahler GSRS. If $f$ is leafwise transnormal, then, up to isometry and scaling, $g$ is Koiso--Cao when $M$ is compact and FIK otherwise. In both cases, $\Isom_0(M,g)\cong U(2)$, and each connected component of a regular level of $f$ is a single orbit.
\end{proposition}

\begin{proof}
Write $g=\sigma^{-2}k$ with $k$ K\"ahler. Suppose first that $M$ is closed. By \cite[Corollary~1.2 and Proposition~3.3]{RT}, $\dd\sigma\wedge\dd f=0$ and, near any regular point of $f$, local Killing fields span the tangent spaces to the levels of $f$. Their extensions to $\widetilde M$ give an orbit of dimension at least three. Since the isometry group preserves the non-constant lifted potential by Proposition~\ref{prop:action}, its identity component acts with cohomogeneity one. By \cite[Theorem~1.1]{DengWang}, the only non-Einstein possibility for $\widetilde M$ is Koiso--Cao. Thus, $\chi(\widetilde M)=4$ and \eqref{eq:cover} gives $N=1$.
If $M$ is non-compact, $g$ is FIK by \cite[Theorem~A and Corollary~1]{DRT}.

Both metrics admit the standard effective isometric action of $U(2)$ \cite{Cao96,FIK,Koiso}. Put $G=\Isom_0(M,g)$. At a regular point $p$ of $f$, the orbit $G\cdot p$ lies in the level hypersurface by Proposition~\ref{prop:action}. The isotropy fixes $\nabla_g f$ and $J\nabla_g f$ and acts faithfully and unitarily on the orthogonal complex line. Thus,
\[
4=\dim U(2)\le\dim G=\dim(G\cdot p)+\dim G_p\le3+1 .
\]
Since $G$ is connected, $G=U(2)$. The orbit is open in the level hypersurface by dimension and closed by compactness. Hence it is a connected component.
\end{proof}

\subsection{Moment coordinates}\label{ss:moment}
Let a two-torus act effectively on $(M,k,J)$ by Hamiltonian holomorphic isometries. For generators $X_1,X_2$ corresponding to a lattice basis, write $\iota_{X_i}\omega_k=-dx_i$. Invariance of the moment map $x=(x_1,x_2)$ makes the orbits isotropic.

The principal isotropy is trivial by commutativity and effectiveness. Conversely, at a two-dimensional orbit the isotropy fixes both the tangent plane of the orbit and its image under $J$ pointwise. Since these planes are orthogonal, the isotropy is trivial. Thus, the union $M_0$ of the two-dimensional orbits is the principal stratum. It is open and dense by the principal orbit theorem \cite{Bredon}, and connected since both its orbit space and its orbits are connected.

We recall the local construction of action--angle coordinates \cite{Abreu98,Abreu01,ACGH,Donaldson,Guillemin}. On $M_0$ the fields $X_i,-JX_i$ commute by holomorphicity and integrability. Denote their flow parameters by $\theta_i,v_i$, respectively. Since $-JX_j=\nabla_k x_j$,
\[
\frac{\partial x_i}{\partial v_j}=k(X_i,X_j)=:H^{ij}.
\]
The inverse matrix is symmetric, so $\sum_i v_i\dd x_i$ is locally the differential of a strictly convex function $U$. In $(x,\theta)$, $\omega_k=\sum_i\dd x_i\wedge\dd\theta_i$ and, by orthogonality,
\begin{equation}\label{eq:toric}
k=U_{ij}\dd x_i\dd x_j+H^{ij}\dd\theta_i\dd\theta_j,\qquad
U_{ij}=\frac{\partial^2 U}{\partial x_i\partial x_j},\qquad
H=(U_{ij})^{-1}.
\end{equation}
We call $U$ the symplectic potential and sum over repeated indices. For invariant functions, $H(\dd u,\dd v)=\langle\dd u,\dd v\rangle_k$. An affine change of $x$ induces the dual change of angles and period lattice. If the torus preserves the soliton data, its generators and their Hamiltonians are analytic by Lemma~\ref{lem:analytic}. Restricting to local analytic sections of $x$, we see that $f,\sigma,H$ are analytic in $x$.

When $M$ is compact, the moment image is a convex polygon $P$ \cite{Atiyah,GS} with the torus orbits as fibers \cite{Delzant,LT}. We also allow labeled polygons. A \emph{labeled defining function} $\ell$ is affine, non-negative on $P$, and zero on the given edge, with $\dd\ell$ the primitive inward normal times the positive integer label. In the smooth case, all labels are one and the normals at each vertex form a lattice basis (the Delzant condition). This holds locally at any fixed point, even when $M$ is non-compact.

By a toric conformally K\"ahler GRS over a domain $V$ in the moment plane, we mean a solution $g=\sigma^{-2}k$ of \eqref{eq:soliton} on $V\times T^2$ with $k$ as in \eqref{eq:toric} and $\sigma,f$ functions of $x$. At a boundary point of a labeled polygon we require smooth extension of $k,\sigma,f$ in the corresponding orbifold chart with $\sigma>0$. We denote the flat connection of the moment plane by $D$.

Near a vertex of a labeled polygon $P$, we use the labeled defining functions $a,b$ of the two adjacent edges as moment coordinates. They identify $P$ with the first quadrant near the origin \cite{Abreu01,LT}. There, $H$ has the following first-order behavior.

\begin{lemma}\label{lem:vertex}
Let $(g,f)$ be a toric conformally K\"ahler GRS with $g=\sigma^{-2}k$ over $P\cap\mathcal U$, where $\mathcal U$ is a neighborhood of a vertex of $P$. In the coordinates $(a,b)$, $f,\sigma$, and $H$ extend analytically to a neighborhood of the origin in $\R^2$. Furthermore,
\begin{equation}\label{eq:jet}
H=2\begin{pmatrix}a&0\\0&b\end{pmatrix}+O(|(a,b)|^2).
\end{equation}
\end{lemma}

\begin{proof}
On a uniformizing chart, the labeled normals form a lattice basis of the covering torus dual to the tangent weights \cite[Lemma~6.2 and its proof]{LT}. Choose $k$-normal coordinates $(\zeta_1,\zeta_2)$ from a unitary weight basis. By equivariance of the exponential map, the Hamiltonian fields of $a,b$ generate the standard rotations of the two coordinate planes.

An invariant analytic function is analytic in $r_i=|\zeta_i|^2$ since each rotation forces the exponents of $\zeta_i,\bar\zeta_i$ in its Taylor series to agree. By Lemma~\ref{lem:analytic}, this applies to $f,\sigma,a,b$ and the pairings $H^{ij}$ of the two fields. At the origin, $k$ and $\omega_k$ are standard. Thus, the moment equations $\iota_{X_a}\omega_k=-da$, $\iota_{X_b}\omega_k=-db$ and the pairings give
\[
(a,b)=\tfrac12(r_1,r_2)+O(|r|^2),\qquad
H=\operatorname{diag}(r_1,r_2)+O(|r|^2).
\]
The analytic inverse function theorem gives the required extension and the expansion of $H$.
\end{proof}

\begin{lemma}\label{lem:kahler-extension}
Let $h$ be a smooth Riemannian metric on a toric surface $M$, possibly an orbifold. Any K\"ahler form of $h$ on the principal stratum $M_0$ extends uniquely to a K\"ahler form of $h$ on $M$.
\end{lemma}

\begin{proof}
Work in a relatively compact uniformizing chart. A K\"ahler form $\omega$ of $h$ on $M_0$ is bounded, closed, and coclosed. The $\varepsilon$-neighborhood of the toric divisors has volume $O(\varepsilon^2)$. Cutting off there with derivatives of order $O(\varepsilon^{-1})$ gives an error of order $O(\varepsilon)$ in the weak equations. Thus, $\omega$ is weakly closed and coclosed across the divisors and extends smoothly by elliptic regularity. Parallelism and compatibility with $h$ persist by continuity. By density, these local extensions agree on overlaps and descend to $M$.
\end{proof}

\subsection{The soliton equation on the moment plane}\label{ss:moment-equation}
We begin with the $J$-anti-invariant part \eqref{eq:two}. For an invariant function $u=u(x)$, we have
\[
\Hess_k u=u_i\Hess_k x_i+u_{ij}\dd x_i\otimes\dd x_j .
\]
Each $x_i$ is a Killing potential, so the first term is $J$-invariant. The second term vanishes in the angle directions. Since $J$ interchanges the moment and angle directions, the restriction of $(\Hess_k u)^-$ to the moment directions is $\frac12 D^2u$. Thus, by Lemma~\ref{lem:conformal}, $\Ric_g$ is $J$-invariant if and only if $\sigma$ is affine. Furthermore, \eqref{eq:two} becomes
\begin{equation}\label{eq:flat}
D^2 Y=\tfrac14Y\dd f\otimes\dd f,\qquad
D^2\tau=(f-2)D^2\sigma .
\end{equation}

For the $J$-invariant part, we introduce the following operator on invariant functions
\[
\mathcal L u=\sigma^{-2}(\Delta_g u-\langle\dd f,\dd u\rangle_g).
\]
Write $(\div_D H)^i=D_jH^{ij}$ and put
\begin{equation}\label{eq:Z}
Z=H\dd\log Y-\tfrac12\div_D H,\qquad
\Lambda=D^2\log Y=\tfrac14\dd f\otimes\dd f-\dd\log Y\otimes\dd\log Y .
\end{equation}
The last equality follows from \eqref{eq:flat}. Here $H$ maps covectors to vectors and $(DZ)^i{}_j=D_jZ^i$. By \eqref{eq:trace} below, the drift of $\mathcal L$ in moment coordinates is $-2Z$.

In the interior, symmetry of $D^3U$ gives $D_jH^{ij}=-H^{il}H^{jr}U_{jlr}=H^{il}D_l\log\det H$. Thus,
\[
Z=-\nabla_k\log\frac{\sqrt{\det H}}{Y},
\]
where $\sqrt{\det H}$ is proportional to the $k$-volume of the orbit. The formula for $Z$ in \eqref{eq:Z} also makes sense at a fixed point.

\begin{proposition}\label{prop:field}
In moment coordinates, the soliton equation is equivalent to the first equation of \eqref{eq:flat} and
\begin{align}
DZ&=H\Lambda-\Phi\,\id,\label{eq:vf}\\
\Phi&=\tr(H D^2\log\sigma)-2Z(\log\sigma)-\lambda/\sigma^2, \label{eq:phi}\\
\tr(H D^2f)-2Z(f)&=(4\lambda-C_0-2\lambda f)/\sigma^2 .\label{eq:hamZ}
\end{align}
\end{proposition}

\begin{proof}
Since the volume density of $k$ in \eqref{eq:toric} is one, the conformal change formula for the Laplacian gives
\begin{equation}\label{eq:trace}
\mathcal L u=\Delta_k u-2\langle\dd\log Y,\dd u\rangle_k
=Y^2\div_D(Y^{-2}H\dd u)=\tr(H D^2u)-2Z(u).
\end{equation}
Taking $u=\log\sigma$ and $u=f$ gives \eqref{eq:phi} and \eqref{eq:hamZ} by \eqref{eq:conformal} and \eqref{eq:ham}, respectively.

The mixed components of the $J$-invariant part of \eqref{eq:conformal} vanish by the local isometry $(x,\theta)\mapsto(x,-\theta)$. Since $J$ interchanges the moment and angle directions, it suffices to compute the block in the moment directions. We claim that
\[
(\Hess_k u)^+_{xx}=\tfrac12 H^{-1}D(H\dd u),\qquad
(\Ric_k)_{xx}=-\tfrac12 H^{-1}D(\div_D H).
\]
Indeed, $d^cu=-du\circ J=(H\dd u)^i\dd\theta_i$. Evaluating $dd^cu(\cdot,J\cdot)=2(\Hess_k u)^+$ on the coordinate fields and using $J\partial_{x_i}=U_{ij}\partial_{\theta_j}$ gives the first formula. For the second, we apply \eqref{eq:killing} to each Killing potential $x_i$ and use $\Delta_k x_i=(\div_D H)^i$.

Multiplying the $J$-invariant block on the left by $H$, we obtain
\[
-\tfrac12D(\div_D H)+Y^{-1}D(H\dd Y)
-\tfrac14H(\dd f\otimes\dd f)+\Phi\,\id=0 .
\]
This is \eqref{eq:vf} since $Y^{-1}D(H\dd Y)=D(H\dd\log Y)+H(\dd\log Y\otimes\dd\log Y)$. The $J$-anti-invariant part gives \eqref{eq:flat}.
\end{proof}

\section{The level sets of the potential function}\label{sec:levels}

\subsection{Parallel lines and pencils}
For a product metric $k$, setting $V=\nabla_g f$ in \cite[(2.19)--(2.22)]{FT} gives $S^i=2\sigma\sigma_i+\sigma^2 f_i$ and recovers \eqref{eq:flat}. Since \eqref{eq:flat} is independent of $U$, the following refinement of $\det D^2\sigma=0$ in \cite[(2.26)]{FT} holds for any toric $k$.

\begin{lemma}\label{lem:rank}
Let $f$ and $\sigma$ satisfy \eqref{eq:flat} on a moment chart. On the regular set of $f$, there is a smooth function $h$ such that
\[
D^2\sigma=h\dd f\otimes\dd f .
\]
\end{lemma}

\begin{proof}
Differentiating $\dd\tau_i=(f-2)\dd\sigma_i$ gives $\dd f\wedge\dd\sigma_i=0$. The assertion follows by symmetry of $D^2\sigma$, with $h=\sigma_{ii}/f_i^2$ wherever $f_i\ne0$ (no summation).
\end{proof}

By Lemma~\ref{lem:rank} and \eqref{eq:flat}, $\dd\sigma$ and $\dd\tau$ are constant along each connected regular level curve of $f$. Since $\sigma\dd f=\dd\tau-f\dd\sigma$ is then constant, the curve lies on a line along which $\sigma$ is affine.

\begin{samepage}
\begin{theorem}\label{thm:lines}
Let $V\subset\R^2$ be a convex open set and let $\sigma>0$ and $f$ be real analytic on $V$, with $f$ non-constant and continuous on $\overline V$. Suppose that $Y=\sigma e^{f/2}$ satisfies the first equation of \eqref{eq:flat}. Then exactly one of the following holds.
\begin{enumerate}
\item Both $f$ and $\sigma$ are functions of a non-constant affine function $z$, unique up to an affine change of one variable. We call this the \emph{parallel type}.
\item There is a unique $c\notin\overline V$ such that
\begin{equation}\label{eq:euler}
\dd f(x-c)=0,\qquad \dd\sigma(x-c)=\sigma .
\end{equation}
We call this the \emph{pencil type} with center $c$.
\end{enumerate}
\end{theorem}
\end{samepage}
\begin{figure}[!htb]
	\centering
	\begin{tikzpicture}[toric diagram,scale=1.06]
		\fill[toricFill] (0,0) ellipse (2.46 and 1.36);
		\begin{scope}
			\clip (0,0) ellipse (2.46 and 1.36);
			\foreach \h in {-1.09,-.77,-.46,.46,.77,1.09}
			\draw[level line] (-2.6,\h)--(2.6,\h);
			\draw[chosen level] (-2.6,0)--(2.6,0);
		\end{scope}
		\begin{scope}[shift={(8.55,0)}]
			\coordinate (c) at (-4.22,0);
			\foreach \m in {-.348,-.248,-.135,.135,.248,.348}
			\draw[line extension] (c)--(-.95,{3.27*\m});
			\draw[line extension,draw=toricLevel] (c)--(0,0);
			\fill[toricFill] (0,0) ellipse (2.46 and 1.36);
			\begin{scope}
				\clip (0,0) ellipse (2.46 and 1.36);
				\foreach \m in {-.348,-.248,-.135,.135,.248,.348}
				\draw[level line] (c)--(2.6,{6.82*\m});
				\draw[chosen level] (c)--(2.6,0);
			\end{scope}
			\node[toric point,label=below:$c$] at (c) {};
		\end{scope}
		\foreach \offset in {0,8.55} {
			\begin{scope}[shift={(\offset,0)}]
				\draw[chart boundary] (0,0) ellipse (2.46 and 1.36);
				\draw[tangent arrow] (-.38,0)--(.85,0);
				\node[toric point] at (-.38,0) {};
				\node[below,level label] at (-.38,-.07) {$p$};
				\node[above,level label,text=toricLevel] at (.37,.07) {$X_p$};
				\node at (2.08,1.12) {$V$};
			\end{scope}
		}
		\node at (0,-1.78) {Parallel type \quad $X=X_p$};
		\node at (8.55,-1.78) {Pencil type \quad $X=\varepsilon(x-c)$};
	\end{tikzpicture}
	\caption{The level lines of $f$ and the tangent field $X$ extending $X_p$. Along each line, $\sigma$ is constant in the parallel case and proportional to the distance from $c$ in the pencil case. The dashed extensions meet outside $\overline V$.}
	\label{fig:levels}
\end{figure}
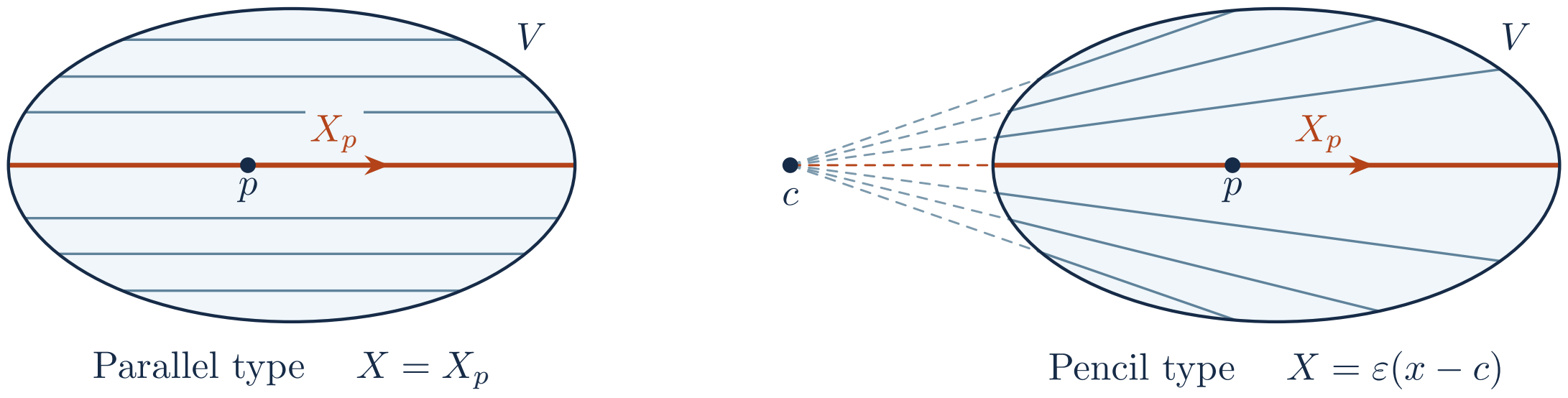

\begin{proof}
From a single tangent vector we construct an affine field tangent to all the level curves of $f$ (Figure~\ref{fig:levels}). Fix a regular point $p$ and $0\ne X_p\in\ker\dd f_p$. Put
\[
\varepsilon=(\dd\log\sigma)_p(X_p),\qquad X(x)=X_p+\varepsilon(x-p).
\]
We claim that $Xf=0$ and $X\sigma=\varepsilon\sigma$. Indeed, set $A=X\sigma-\varepsilon\sigma$ and $B=X\tau-\varepsilon\tau$. Both vanish at $p$, and $B-fA=\sigma Xf$. Since $DX=\varepsilon\,\id$, the first derivatives of $\sigma,\tau$ cancel when we differentiate $A,B$. The equations in \eqref{eq:flat} are equivalent by the product rule. Thus, by Lemma~\ref{lem:rank},
\[
\dd A=D^2\sigma(X,\cdot)=\frac{h}{\sigma}(B-fA)\dd f,\qquad
\dd B=D^2\tau(X,\cdot)=(f-2)\dd A .
\]
Here $f,\sigma$, and hence $h$, are given. Thus, along each segment from $p$ on which $\dd f\ne0$, the pair $(A,B)$ solves a homogeneous linear system of ordinary differential equations with zero initial values. By uniqueness, $A=B=0$ near $p$ and, by analyticity, throughout $V$.

If $\varepsilon=0$, then $X=X_p$ annihilates both functions. By convexity, each line parallel to $X_p$ meets $V$ in a connected set, giving (i). Otherwise, $X=\varepsilon(x-c)$ with $c=p-X_p/\varepsilon$, giving \eqref{eq:euler}. If $c\in\overline V$, then for every $x\in V$ the segment $c+t(x-c)$, $0<t\le1$, lies in $V$. Constancy of $f$ along the segment and continuity at $c$ would give $f(x)=f(c)$, a contradiction. Conversely, each alternative gives such a field. Its value at $p$ spans $\ker\dd f_p$ and determines $\varepsilon$ by $X\sigma=\varepsilon\sigma$. Thus, $X$ is unique up to scaling, which determines the parallel direction or the center of the pencil.
\end{proof}

\begin{remark}
In the pencil case, work where $\dd f\ne0$ and $\sigma_{22}\ne0$. By Lemma~\ref{lem:rank}, $v=\sigma_{12}/\sigma_{22}=f_1/f_2$. Thus, the rulings $x_2+v x_1=\psi(v)$ of \cite[Theorem~3.3(iii), (3.4)]{FT} are the level lines of $f$. By Theorem~\ref{thm:lines}, $\psi(v)=c_2+c_1v$. Translating $c$ to the origin gives the homogeneity assumed in \cite[Theorem~1.1]{FT}.
\end{remark}

On an arbitrary connected moment domain, we say that a GRS is of \emph{pencil type} if \eqref{eq:euler} holds for some fixed $c$. By analyticity, it suffices to verify these identities on one open subchart. On the convex chart $V$ of Theorem~\ref{thm:lines}, both cases reduce \eqref{eq:flat} to the same ordinary differential equation. In the pencil case, separate $c$ from $\overline V$ and choose affine coordinates with $x_1>c_1$ on $V$. Each ray meets $V$ in a connected set, so \eqref{eq:euler} gives
\[
m=\frac{x_2-c_2}{x_1-c_1},\qquad f=F(m),\qquad
Y=(x_1-c_1)\mathcal Y(m).
\]
Since $D^2Y=(x_1-c_1)\mathcal Y''\dd m\otimes\dd m$, \eqref{eq:flat} is equivalent to $\mathcal Y''=F'^2\mathcal Y/4$. In the parallel case, replace $m$ by the Killing potential $z$ and $\mathcal Y$ by $Y$.

\subsection{The Ricci--Hessian equation}
In the parallel case, $f$ and $\sigma$ are functions of a common Killing potential $z$, namely an affine function of the moment coordinates. By Lemma~\ref{lem:reparam}, the same conclusion holds locally near each regular point of $f$ whenever $\dd f\wedge\dd\sigma=0$.

Let $z$ be any non-constant Killing potential with $\dd f\wedge\dd z=\dd\sigma\wedge\dd z=0$. We require no periodicity of $J\nabla_k z$. Near a regular point of $z$, write $f,\sigma$ as functions of $z$, denote differentiation in $z$ by a prime, and put
\[
W=|dz|_k^2,\qquad v=(\log\sigma)',\qquad
\alpha=2(\log Y)'=2v+f',\qquad
\Psi=\tfrac12(\alpha W-\Delta_k z).
\]
If $z$ is affine in moment coordinates, \eqref{eq:trace} gives
\[
Z(z)=-\tfrac12\mathcal L z=(\log Y)'W-\tfrac12\Delta_k z=\Psi .
\]
The next lemma requires no symmetry assumption. It shows that $\Psi$ depends locally on $z$, although we do not yet know this for $W$ or $\Delta_k z$.

\begin{lemma}\label{lem:parallel}
Near each regular point of $z$, we have $\Psi=\Psi(z)$ and
\begin{align}
\Psi'&=\lambda\sigma^{-2}+2v\Psi+\tfrac12 f''W,\label{eq:prime}\\
\sigma^2(f''W-2f'\Psi)&=4\lambda-C_0-2\lambda f.\label{eq:firstint}
\end{align}
\end{lemma}

\begin{proof}
Since $(\Hess_k z)^-=0$ and $(\dd z\otimes\dd z)^-\ne0$, the first equation in \eqref{eq:two} gives $Y''=f'^2Y/4$. Thus, the terms involving $\dd z\otimes\dd z$ cancel in \eqref{eq:conformal} and we obtain
\begin{equation}\label{eq:rh}
\Ric_k+\alpha\Hess_k z=-\Phi k .
\end{equation}
Evaluating on $\nabla_k z$ and using \eqref{eq:killing}, we obtain
\[
\dd\Delta_k z=\alpha\dd W+2\Phi\dd z,\qquad
\dd\Psi=\big(\tfrac12\alpha'W-\Phi\big)\dd z .
\]
In particular, $\Psi$ is locally a function of $z$. To compute $\Psi'$, we use \eqref{eq:conformal} to write
\[
-\Phi=\frac{\lambda}{\sigma^2}-v'W-v\Delta_k z+\alpha v W
=\frac{\lambda}{\sigma^2}-v'W+2v\Psi .
\]
As $\alpha'=2v'+f''$, we get \eqref{eq:prime}.

To obtain a second relation between $W$ and $\Psi$, we compute
\[
\Delta_g f-|df|_g^2
=\sigma^2\big(f''W+f'\Delta_k z-(2v+f')f'W\big)
=\sigma^2(f''W-2f'\Psi).
\]
By \eqref{eq:ham}, the left-hand side is $4\lambda-C_0-2\lambda f$. This gives \eqref{eq:firstint}.
\end{proof}

\subsection{Aligned GRS}\label{ss:aligned}
For the Ricci--Hessian equation \eqref{eq:rh}, the argument of \cite[Theorem~A]{DP} shows that $W$ and $\Delta_k z$ are locally functions of $z$ wherever $\alpha''+\alpha\alpha'=2(Y''/Y)'=f'f''$ is non-zero. See also \cite{DM,Maschler08,Maschler} on special K\"ahler--Ricci potentials. Here \eqref{eq:firstint} determines $W$ directly wherever $f''\ne0$. In the affine case, $W$ drops out of both equations, giving two expressions for $\Psi'$ instead.

\begin{proposition}\label{prop:common}
Let $(M^4,g,f)$ be a GRS with $\lambda\ne0$ and $g=\sigma^{-2}k$, where $k$ is K\"ahler. On a connected open set $\mathcal U\subset M$, suppose that $k$ admits a non-constant Killing potential $z$ satisfying
\[
\dd\sigma\wedge\dd z=\dd f\wedge\dd z=0.
\]
Then the following hold on $\mathcal U$, where primes denote differentiation in $z$ on $\{\dd z\ne0\}$.
\begin{enumerate}[label=\textup{(\alph*)},leftmargin=2em,labelwidth=1.5em,align=right]
\item If $f''\equiv0$, then either $f$ or $\sigma$ is constant.
\item Otherwise, both $f$ and $\sigma$ are non-constant, and $|dz|_k^2$ and $\Delta_k z$ are locally functions of $z$ at each regular point of $z$. Near each regular point of $f$, the function $f$ is isoparametric for $g$ and $k$ is of Calabi type over a surface of constant Gauss curvature.
\end{enumerate}
\end{proposition}
\begin{proof}
Every regular point $p$ of $f$ is regular for $z$. Indeed, $z$ is locally a function of $f$, so $\dd z_p=0$ would force the Killing field $J\nabla_k z$ to vanish along the level hypersurface through $p$. Its derivative at $p$ would be skew-symmetric of rank at most one, hence zero. This would make the field identically zero, a contradiction \cite{Kobayashi58}.

\emph{(a)} Suppose that $f''\equiv0$ and $f$ is non-constant. Near a regular point of $f$, $f'$ is a non-zero constant. Differentiating \eqref{eq:firstint} gives $(\sigma^2\Psi)'=\lambda$. Comparing with \eqref{eq:prime}, we obtain
\[
\frac{\lambda}{\sigma^2}-2v\Psi=\Psi'
=\frac{\lambda}{\sigma^2}+2v\Psi .
\]
Thus, $v\Psi=0$. Since $\sigma^2\Psi$ has non-zero slope, $v=(\log\sigma)'$ vanishes by continuity. Analyticity now gives constancy of $\sigma$ on $\mathcal U$.

\emph{(b)} Suppose that $f''\not\equiv0$. Clearly $f$ is non-constant, and constant $\sigma$ would give $f''=0$ by $Y''=f'^2Y/4$. By \eqref{eq:firstint}, $\dd W\wedge\dd z=0$ wherever $f''\ne0$. Since the Killing field $J\nabla_k z$ is analytic, so are $z$ and $W$. Thus, the identity holds throughout $\mathcal U$, and both $W$ and $\Delta_k z=\alpha W-2\Psi$ depend locally on $z$ at its regular points.

Near a regular point of $f$, we can invert $f=f(z)$. By \eqref{eq:ham},
\[
|df|_g^2=\sigma^2 f'^2 W,\qquad
\Delta_g f=4\lambda-C_0-2\lambda f+|df|_g^2
\]
are then functions of $f$. Thus, $f$ is locally isoparametric. Since $\dd\sigma\wedge\dd f=0$ here, \cite[Proposition~3.3]{RT}, valid for every $\lambda$, gives the Calabi description over a surface of constant Gauss curvature, including the product case. Its Killing potential $\widetilde z$ is a function of $f$ and hence of $z$. It is affine in $z$ since $0=(\Hess_k\widetilde z)^-=\widetilde z''(\dd z\otimes\dd z)^-$. Thus, in the original variable $z$,
\[
k=\frac{\dd z^2}{W(z)}+W(z)\vartheta^2+(qz+d_0)g_\Sigma,\qquad
\vartheta=W^{-1}k(J\nabla_k z,\cdot),\qquad
\dd\vartheta=q\,\omega_\Sigma ,
\]
where $q,d_0$ are constants and $\omega_\Sigma$ is the area form of $g_\Sigma$ with its complex orientation.
\end{proof}

\begin{proof}[Proof of Theorem~\ref{thm:B}]
By Lemma~\ref{lem:analytic}, $\dd f\wedge\dd\sigma=0$ on $M$. Near each regular point of $f$, choose $z$ as in Lemma~\ref{lem:reparam}. Since neither $f$ nor $\sigma$ can be constant on an open set, Proposition~\ref{prop:common}(b) applies. In particular, $|df|_g^2$ is locally constant along each regular level. The reverse implication follows from \cite[Theorem~1.2 and Corollary~1.1]{RT}.
\end{proof}

\begin{remark}\label{rem:maschler}
For non-constant $\alpha$ in \eqref{eq:rh}, the functional dependence in Proposition~\ref{prop:common}(b) also follows from the proof of \cite[Theorem~6.2]{Maschler}. If $\alpha$ is constant, the associated two-form on the left of \eqref{eq:rh} is closed, so $\dd\Phi\wedge\omega_k=0$. Hence $\Phi$ is constant and $k$ is itself a K\"ahler--Ricci soliton. The discussion following that theorem leaves open whether $\sigma$ can be non-constant. In this case, $f'^2=4Y''/Y=\alpha^2$, so $f$ is affine in $z$. Thus, in dimension four, if $\lambda\ne0$ and $f$ is non-constant, Proposition~\ref{prop:common}(a) forces $\sigma$ to be constant.
\end{remark}

\section{The pencil case}\label{sec:vertex}

\begin{figure}[!htb]
\centering
\begin{tikzpicture}[toric diagram,scale=0.94,declare function={
  om=0.4; NN=1.549193; LL=1.4525;                                  
  nh(\u)=LL*sin(deg(om*\u))/(om*NN); nv(\u)=LL*NN*cos(deg(om*\u)); 
  gr(\u)=exp(0.2*\u);                                              
  ex(\t)=2.4*1.95*cos(\t)/(2.35+1.1*sin(\t)); ey(\t)=4.6/(2.35+1.1*sin(\t));}] 
  \tikzset{sigma level/.style={draw=black!50,line width=.6pt},
    unit curve/.style={draw=toricInk,line width=1.05pt},
    sector/.style={fill=toricLevel,fill opacity=.14},
    dashed xi/.style={draw=toricInk!80,dash pattern=on 2.6pt off 2.3pt,line width=.6pt},
    dashed eta/.style={draw=toricTeal,dash pattern=on 2.6pt off 2.3pt,line width=.6pt},
    dashed f/.style={draw=toricLevel,dash pattern=on 2.6pt off 2.3pt,line width=.6pt}}
  \begin{scope}
    \fill[toricFill] (0,2.35) ellipse (1.95 and 1.1);
    \foreach \a in {-1.6,0}
      \fill[sector] (0,0)--plot[domain=\a:{\a+.8},samples=14] ({nh(\x)},{nv(\x)})--cycle;
    \foreach \u in {-1.6,-.8,0,1.6}
      \draw[line extension] (0,0)--({nh(\u)},{nv(\u)});
    \begin{scope}
      \clip (0,2.35) ellipse (1.95 and 1.1);
      \foreach \u in {-1.6,-.8,0,1.6}
        \draw[level line] (0,0)--({2.4*nh(\u)},{2.4*nv(\u)});
      \foreach \k in {.75,1.27}
        \draw[sigma level] plot[domain=-2.6:2.4,samples=50] ({\k*nh(\x)*gr(\x)},{\k*nv(\x)*gr(\x)});
      \draw[chosen level] (0,0)--({2.4*nh(.8)},{2.4*nv(.8)});
      \draw[unit curve] plot[domain=-2.4:2.4,samples=50] ({nh(\x)},{nv(\x)});
    \end{scope}
    \draw[chart boundary] (0,2.35) ellipse (1.95 and 1.1);
    \draw[tangent arrow] (0,0)--({nh(.8)},{nv(.8)});
    \draw[tangent arrow] ({nh(.8)},{nv(.8)})--({nh(.8)+LL*cos(deg(om*.8))/NN},{nv(.8)-LL*NN*om*sin(deg(om*.8))});
    \node[toric point,label=below:$c$] at (0,0) {};
    \node[text=toricLevel] at (.56,.8) {$n$};
    \node[text=toricLevel] at (1.3,2.3) {$n'$};
    \node[text=toricLevel] at (1.45,3.62) {$f=\mathrm{const}$};
    \node at (-2.1,1.42) {$y=1$};
    \node[text=black!64] at (-1.75,3.5) {$\sigma=\mathrm{const}$};
  \end{scope}
  \draw[toricAxis,-{Stealth[length=6pt]},line width=.75pt] (2.3,2.35)--(3.2,2.35) node[midway,above=1pt] {$w=0$};
  \begin{scope}[shift={(5.5,0)}]
    \fill[toricFill] (0,2.35) ellipse (1.95 and 1.1);
    \draw[black!58,line width=.5pt] (-2.25,0)--(2.25,0);
    \foreach \u in {-1.6,-.8,0,1.6}
      \draw[line extension] (0,0)--({\u*LL/NN},{LL*NN});
    \draw[dashed xi] (-1.917,0)--(.876,2.629);
    \draw[dashed eta] (1.917,0)--(.876,2.629);
    \draw[dashed f] (0,0)--(.876,2.629);
    \begin{scope}
      \clip (0,2.35) ellipse (1.95 and 1.1);
      \foreach \u in {-1.6,-.8,0,1.6}
        \draw[level line] (0,0)--({2.4*\u*LL/NN},{2.4*LL*NN});
      \foreach \k in {.75,1,1.27}
        \draw[sigma level] (-2.2,{\k*LL*NN})--(2.2,{\k*LL*NN});
      \draw[chosen level] (0,0)--({2.4*.8*LL/NN},{2.4*LL*NN});
      \draw[xi edge] (-1.917,0)--({-1.917+1.5*2.793},{1.5*2.629});
      \draw[eta edge] (1.917,0)--({1.917-1.5*1.041},{1.5*2.629});
    \end{scope}
    \draw[chart boundary] (0,2.35) ellipse (1.95 and 1.1);
    \node[toric point] at (.876,2.629) {};
    \node[toric point,label=below:$c$] at (0,0) {};
    \node[toric point,label=below:$p_-$] at (-1.917,0) {};
    \node[toric point,label=below:$p_+$] at (1.917,0) {};
    \node[text=toricLevel] at (1.45,3.62) {$f=\mathrm{const}$};
    \node[text=black!64] at (-1.75,3.5) {$\sigma=\mathrm{const}$};
  \end{scope}
  \draw[toricAxis,-{Stealth[length=6pt]},line width=.75pt] (7.8,2.35)--(8.7,2.35) node[midway,above=1pt] {$y=\frac s\sigma$};
  \begin{scope}[shift={(10.85,0)},scale=.86]
    \fill[toricFill] plot[domain=0:360,samples=90,smooth cycle] ({ex(\x)},{ey(\x)});
    \draw[black!58,line width=.5pt] (-2.35,0)--(3.05,0);
    \draw[dashed xi] (2.55,0)--(.8,1.75);
    \draw[dashed eta] (-.95,0)--(.8,1.75);
    \draw[dashed f] (.8,0)--(.8,1.75);
    \begin{scope}
      \clip plot[domain=0:360,samples=90,smooth cycle] ({ex(\x)},{ey(\x)});
      \foreach \u in {-1.6,-.8,0,1.6} \draw[level line] (\u,0)--(\u,4);
      \foreach \k in {.75,1,1.27} \draw[sigma level] (-3,{4.6/(\k*2.25)})--(3,{4.6/(\k*2.25)});
      \draw[chosen level] (.8,0)--(.8,4);
      \draw[xi edge] (2.55,0)--(-1.45,4);
      \draw[eta edge] (-.95,0)--(3.05,4);
    \end{scope}
    \draw[chart boundary] plot[domain=0:360,samples=90,smooth cycle] ({ex(\x)},{ey(\x)});
    \foreach \p in {(.8,1.75),(-.95,0),(.8,0),(2.55,0)} \node[toric point] at \p {};
    \node[below=2.5pt,text=toricTeal] at (-.95,0) {$\eta$};
    \node[below=2.5pt,text=toricLevel] at (.8,0) {$f$};
    \node[below=2.5pt] at (2.55,0) {$\xi$};
    \node[text=toricLevel,right=0pt] at (.8,.62) {$y$};
  \end{scope}
  \node at (0,-1.1) {(a) $x-c=n(f)/y$};
  \node at (5.5,-1.1) {(b) $\sigma,\tau$ affine};
  \node at (11.1,-1.1) {(c) $\xi=f+y$, $\eta=f-y$};
\end{tikzpicture}
\caption{The main steps of Section~\ref{sec:vertex}. (a) On rays at equal steps of $f$, the vector $n(f)$ sweeps out equal areas. The level curves of $\sigma$ may bend. (b) When the slope $s$ is constant ($w=0$), they are parallel lines. (c) With $y=s/\sigma$ as height, the rays become parallel, and the lines through $p_-$ and $p_+$ become the two diagonals. These are orthogonal for $k$.}
\label{fig:steps}
\end{figure}
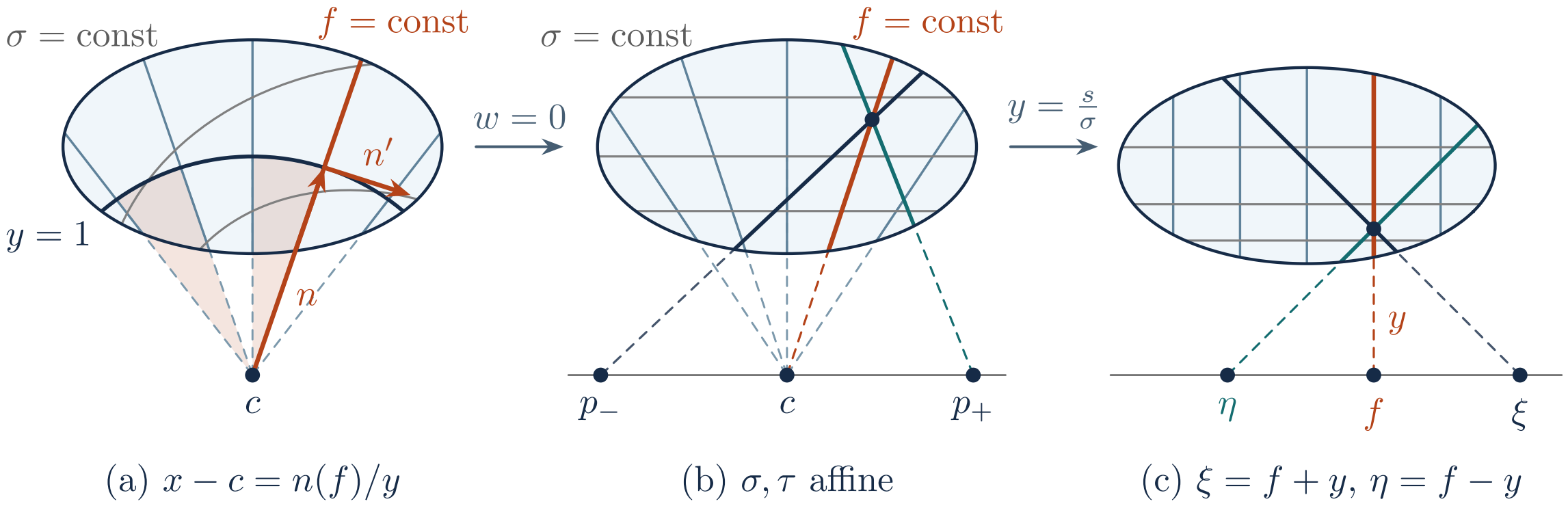

In this section, we prove Theorem~\ref{thm:C}. Along each ray from the center $c$, $f$ is constant and $\sigma$ is homogeneous of degree one. If $|df|_g^2$ is also constant along each ray, (ii) follows from \cite[Theorem~1.2]{RT}. Otherwise, the soliton equation implies that, after a normalization, $\sigma$ has the same slope along every ray. Thus, $\sigma$ and $\tau=\sigma f$ are affine (Proposition~\ref{prop:interior}). We then obtain two pencils of lines which are orthogonal for $k$ and whose centers are symmetric about $c$. By K\"ahler geometry, $g$ is orthotoric for the opposite orientation (Lemma~\ref{lem:opposite}), which gives (i). Finally, the soliton equation determines the two profiles of $g$ (Lemma~\ref{lem:separate}). Figure~\ref{fig:steps} shows the main steps.

\subsection{The geometry of the pencil and separation of variables}
Let $c=(c_1,c_2)$ be the center of the pencil in the moment coordinates $x=(x_1,x_2)$. We call a convex moment chart of pencil type a \emph{regular pencil chart} if $\dd f\ne0$ and $x_1\ne c_1$ on it. On such a chart, $f$ distinguishes the rays. We choose a vector $n(f)$ along each ray so that $\det(n,n')$ is a non-zero constant and introduce coordinates $(f,y)$ by
\begin{equation}\label{eq:ray}
x-c=\frac{n(f)}{y},\qquad y>0,\qquad \sigma=\frac{s(f)}{y}.
\end{equation}
Such a choice exists since, as in Section~\ref{sec:levels}, $f=F(m)$ with $m=(x_2-c_2)/(x_1-c_1)$ and $F'\ne0$. Explicitly, we can take
\[
n(f)=\operatorname{sgn}(x_1-c_1)\sqrt{|F'(m)|}\,(1,m),\qquad m=F^{-1}(f).
\]
Any other choice differs by a positive constant factor, which also multiplies $y$ and $s$. By homogeneity, $\sigma$ is linear in $1/y$ along each ray, with slope $s$. Differentiation of $\det(n,n')$ gives, for some function $q$ of $f$,
 \[n''=qn.\]
 With $f$ as time, this is motion in a central force field, and $n$ sweeps out area at a constant rate (Figure~\ref{fig:steps}(a)).

To compare neighboring rays, put $w=s'/s$. In the coordinates $(f,y)$, the inverse of the metric $U_{ij}\dd x_i\dd x_j$ on the orbit space is given by
\begin{equation}\label{eq:ELG}
\begin{pmatrix}
H(\dd f,\dd f)&H(\dd f,\dd y)\\
H(\dd f,\dd y)&H(\dd y,\dd y)
\end{pmatrix}=:y^2\begin{pmatrix}E&L\\L&G\end{pmatrix}.
\end{equation}
Since $\sigma=s/y$, the functions $s^2E$, $s^2L$, and $s^2G$ are $|df|_g^2$, $\langle\dd f,\dd y\rangle_g$, and $|dy|_g^2$, respectively. The next lemma shows that $\sigma$ is affine precisely when $w=0$, that is, when $s$ is constant. By Subsection~\ref{ss:moment-equation}, this is equivalent to $J$-invariance of $\Ric_g$. Put
\[
K=\frac{4\lambda-C_0-2\lambda f}{s^2}.
\]

\begin{lemma}\label{lem:derivatives}
In the coordinates \eqref{eq:ray} we have
\begin{align}
q&=w'+w^2+w,\qquad D^2\sigma=-w\sigma\dd f\otimes\dd f,\label{eq:q}\\
E_f&=L_y+L/y=(w+\tfrac12)E+K/2,\label{eq:EL}\\
G_y&=L_f-G/y+qyE+4wKy.\label{eq:G}
\end{align}
\end{lemma}

\begin{proof}
For any function $\psi$ of one variable, if $\psi''=q\psi$, then $\psi$ is a linear combination of the components of $n$, so $\psi(f)/y$ is affine by \eqref{eq:ray}. In general, at a given point $p$, choose a solution $\ell''=q\ell$ agreeing with $\psi$ to first order at $f(p)$. Let $\eta=\psi-\ell$. Since $\ell(f)/y$ is affine and $\eta(f(p))=\eta'(f(p))=0$, the chain rule gives, at $p$,
\[
D^2\left(\frac{\psi(f)}y\right)
=D^2\left(\frac{\eta(f)}y\right)
=\frac{\eta''}y\dd f\otimes\dd f
=\frac{\psi''-q\psi}y\dd f\otimes\dd f .
\]
Taking $\psi=e^{f/2}s$ and using \eqref{eq:flat} gives $q=s''/s+w$. Taking $\psi=s$ now gives \eqref{eq:q}. The choices $\psi=1$ and $\psi(f)=f$ give
\begin{equation}\label{eq:hessfy}
D^2f=\dd f\odot\dd y/y,\qquad D^2y=qy\dd f\otimes\dd f+2\dd y\otimes\dd y/y .
\end{equation}

Recall the vector field $Z$ in \eqref{eq:Z}. Since $f$ distinguishes the rays, $Z(f)$ plays the role of $Z(z)=\Psi$ in the parallel case. To obtain the remaining equations, it suffices to differentiate $Z(f)$. By \eqref{eq:hessfy}, Hamilton's identity \eqref{eq:hamZ} gives
\begin{equation}\label{eq:Zf}
Z(f)=yL-y^2K/2 .
\end{equation}
On the other hand, \eqref{eq:vf} gives
\[
\dd(Z(f))=\Lambda(H\dd f,\cdot)-\Phi\dd f+D^2f(Z,\cdot).
\]
As $\dd\log Y=(w+\frac12)\dd f-\dd y/y$, the $y$-component is
\[
\partial_y(Z(f))=(w+\tfrac12)yE-yK/2 .
\]
Comparing with \eqref{eq:Zf} yields \[L_y+L/y=(w+\frac12)E+K/2.\] Since $|\partial(x_1,x_2)/\partial(f,y)|$ is a constant multiple of $y^{-3}$, the density for $\mathcal L$ in $(f,y)$ is a constant multiple of $Y^{-2}y^{-3}=e^{-f}/(s^2y)$. Thus, \eqref{eq:trace} gives
\begin{align*}
K=\mathcal L f/y^2&=E_f+L_y+L/y-(2w+1)E,\\
\mathcal L y/y^2&=L_f+G_y+G/y-(2w+1)L .
\end{align*}
The first line now gives the remaining equality in \eqref{eq:EL}.

For the $f$-component, we use $\log\sigma=\log s-\log y$. By \eqref{eq:trace}, \eqref{eq:phi}, and \eqref{eq:hessfy},
\begin{align*}
2Z(y)/y^2&=qyE+2G/y-\mathcal L y/y^2,\\
\Phi/y&=y(w'E+wK-\lambda/s^2)+G/y-\mathcal L y/y^2 .
\end{align*}
As $\frac14-(w+\frac12)^2=w'-q$, substitution yields
\[
2\partial_f(Z(f))/y=L_f+G_y+G/y-qyE-2y(wK-\lambda/s^2).
\]
Now \eqref{eq:G} follows from \eqref{eq:Zf} and $K'=-2\lambda/s^2-2wK$.
\end{proof}

Lemma~\ref{lem:derivatives} comes from the soliton equation and uses only one component of \eqref{eq:vf}. We next combine it with the K\"ahler condition on $k$, namely that $H^{-1}$ is a Hessian, to study the ratio $G/E=|dy|_k^2/|df|_k^2$. Since
\begin{equation}\label{eq:orthotest}
\langle\dd(f+y),\dd(f-y)\rangle_g=s^2(E-G),
\end{equation}
the functions $f\pm y$ have orthogonal gradients precisely when $G=E$. If $G/E$ is constant, we can achieve this by multiplying $n$ by a constant. We compute $E^2\dd(G/E)$ to avoid division by $E$ at a vertex, where $H$ vanishes.

\begin{lemma}\label{lem:cross}
With the notation of \eqref{eq:ELG},
\begin{align}
E G_y-G E_y&=2qyE^2+4wKyE,\label{eq:crossy}\\
E G_f-G E_f&=-4wKyL.\label{eq:crossf}
\end{align}
\end{lemma}

\begin{proof}
Recall from Subsection~\ref{ss:moment} that $H\dd x_1,H\dd x_2$ commute. Consider
\[
X=H(\dd f)/y=y(E\partial_f+L\partial_y),\qquad
W=H(\dd y)/y=y(L\partial_f+G\partial_y).
\]
Only the derivatives of the coefficients of $\dd f/y,\dd y/y$ in the affine coframe contribute to the bracket. Since $X(y)=W(f)$, \eqref{eq:hessfy} gives
\[
[X,W]=H\big(D_X(\dd y/y)-D_W(\dd f/y)\big)=qy^2E X .
\]
By \eqref{eq:EL} and \eqref{eq:G}, $(yE)_f=(yL)_y$ and $(yG)_y-(yL)_f=y^2(qE+4wK)$. Expanding the bracket in $(f,y)$ gives
\[
\frac{[X,W]}{y^2}
=\binom{E G_y-G E_y}{E G_f-G E_f}
+y(qE+4wK)\binom{-E}{L}.
\]
Comparing the two expressions gives both identities.
\end{proof}

\subsection{Compatibility and rigidity}
As in \cite[\S5, (5.11)--(5.16)]{FT}, we exploit the compatibility of the reduced soliton equations. There, the expressions for a metric coefficient $A(x)$ and its derivative must be independent of the second variable. Here, the soliton equation and the K\"ahler condition determine both first derivatives of $G/E$ by Lemma~\ref{lem:cross}. Comparing mixed derivatives controls $E$ along each ray, while \eqref{eq:EL} controls its variation from ray to ray.

\begin{proposition}\label{prop:interior}
Suppose that $(\lambda,C_0)\ne(0,0)$. Then, on a regular pencil chart, either $s$ is constant or $|df|_g^2$ is a function of $f$. In the first case, $\sigma$ and $\tau$ are independent affine functions.
\end{proposition}

\begin{proof}
Since $E>0$, Lemma~\ref{lem:cross} gives
\begin{equation}\label{eq:transport}
(G/E)_y=2qy+\frac{4wKy}{E},\qquad (G/E)_f=-\frac{4wKyL}{E^2}.
\end{equation}
As $yE_f=(yL)_y$ by \eqref{eq:EL}, the compatibility condition for \eqref{eq:transport} reduces to
\begin{equation}\label{eq:mixed}
4wKLE_y=q'E^3+2(wK)'E^2 .
\end{equation}

Suppose $wKE_y\ne0$ on a rectangle and write \eqref{eq:mixed} as $LE_y=P$. On each ray, $P$ is a polynomial in $E$ divisible by $E^2$. Denote its derivative by $P_E$. We differentiate in $y$, use \eqref{eq:EL} for $L_y$, and divide by $E_y$ to obtain
\begin{equation}\label{eq:poly}
P\,\frac{E_{yy}-E_y/y}{E_y^2}=P_E-(w+\tfrac12)E-\frac K2 .
\end{equation}
In particular, $P\not\equiv0$ on each ray, since otherwise $K=0$.

How does the quotient on the left depend on the ray? By \eqref{eq:EL},
\[
E=se^{f/2}\big(E_1(f)+E_2(y)\big),\qquad E_1'=\frac{K}{2se^{f/2}}\ne0 .
\]
Thus, $se^{f/2}(E_{yy}-E_y/y)/E_y^2$ depends only on $y$ and hence only on $E_2$. By \eqref{eq:poly}, on each ray it is a rational function of $E_2$ with a pole where $E=0$, since $P$ vanishes there and the right-hand side equals $-K/2\ne0$. This pole lies outside the chart. Since $E_2'\ne0$, these rational functions agree wherever defined on a common open interval of values of $E_2$. Hence they are identical. But a rational function has only finitely many poles, whereas the pole $-E_1(f)$ varies with $f$.

Hence $wKE_y\equiv0$. Since $K$ has at most one zero by hypothesis, either $w\equiv0$ or $E_y\equiv0$ by analyticity. In the latter case, $|df|_g^2=s^2E$ is a function of $f$. If $w\equiv0$, then $s$ is constant and $q=0$ by \eqref{eq:q}. Hence $n=n_0+fn_1$ for independent constant vectors $n_0,n_1$. In other words, the force vanishes, and $n$ moves along a line at constant speed. Multiplying \eqref{eq:ray} by $s$ gives
\begin{equation}\label{eq:affineline}
s(x-c)=n_0\sigma+n_1\tau .
\end{equation}
Thus, $\sigma$ and $\tau$ are independent affine functions (Figure~\ref{fig:steps}(b)).
\end{proof}

\begin{remark}
Theorem~\ref{thm:C} and its proof below hold whenever $(\lambda,C_0)\ne(0,0)$. When $\lambda=C_0=0$, we have $K=0$, and \eqref{eq:mixed} gives only $q'=0$. Proposition~\ref{prop:steadyfamily} gives a family for which both alternatives of Theorem~\ref{thm:C} fail even near a smooth vertex.
\end{remark}

\subsection{Orthogonal pencils and the opposite K\"ahler structure}\label{ss:separate}
Suppose that $s$ is constant on a regular pencil chart, so $w=q=0$. By \eqref{eq:affineline}, $(\tau,\sigma)$ are affine coordinates centered at $c$. By Lemma~\ref{lem:cross}, $G/E$ is constant. Multiplying $n$ by a constant, we may assume that $G=E$. Put
\begin{equation}\label{eq:xieta}
\xi=f+y,\qquad \eta=f-y,\qquad \xi-\eta=2y,\qquad\text{where }y=s/\sigma .
\end{equation}
In particular,
\begin{equation}\label{eq:xi}
\xi=\frac{\tau+s}{\sigma},\qquad \eta=\frac{\tau-s}{\sigma}.
\end{equation}
In the $(\tau,\sigma)$-plane, the level lines of $\xi$ and $\eta$ form two pencils with centers $p_{\pm}=(\pm s,0)$ (Figure~\ref{fig:steps}). By \eqref{eq:orthotest}, they are orthogonal for $k$, that is, $H(\dd\xi,\dd\eta)=0$. The elementary symmetric functions of $\xi,\eta$, up to a common factor, are then moment coordinates for a second K\"ahler structure. For the related ambitoric geometry, see \cite{ACG1,ACG2,ACGH,ACGT}, in particular \cite[\S5.4]{ACG1}.

Let $x=(\tau,\sigma)$ with dual angles $\theta_1,\theta_2$. Put
\begin{equation}\label{eq:oppositemoments}
\mu=\frac{1}{2s}\binom{\xi\eta}{\xi+\eta},\qquad
T=\begin{pmatrix}\eta&1\\ \xi&1\end{pmatrix}.
\end{equation}
Here and below, we write $A,B$ for $A(\xi),B(\eta)$.

\begin{lemma}\label{lem:opposite}
Let $k$ be a toric K\"ahler metric over a convex domain in the $(\tau,\sigma)$-plane with $\sigma>0$. Suppose that $H(\dd\xi,\dd\eta)=0$ for $\xi,\eta$ as in \eqref{eq:xi} with a constant $s>0$. Then there are positive functions $A,B$ of one variable such that
\begin{equation}\label{eq:AB}
H(\dd\xi,\dd\xi)=(\xi-\eta)A(\xi),\qquad
H(\dd\eta,\dd\eta)=(\xi-\eta)B(\eta),\qquad H(\dd\xi,\dd\eta)=0 .
\end{equation}
Furthermore, the metric $g=\sigma^{-2}k$, given by
\begin{equation}\label{eq:ortho}
g=\frac{\xi-\eta}{4s^2}\left(\frac{\dd\xi^2}{A}+\frac{\dd\eta^2}{B}\right)
+\frac{A}{\xi-\eta}(\eta\dd\theta_1+\dd\theta_2)^2
+\frac{B}{\xi-\eta}(\xi\dd\theta_1+\dd\theta_2)^2 ,
\end{equation}
is K\"ahler with respect to a complex structure inducing the opposite orientation, with K\"ahler form $\sum_i\dd \mu_i\wedge\dd\theta_i$. In particular, $g$ is orthotoric. Conversely, any two positive functions $A,B$ of one variable define such a metric $k$ by \eqref{eq:AB}.
\end{lemma}

\begin{proof}
By \eqref{eq:xi},
\[
x=\frac{s}{\xi-\eta}\binom{\xi+\eta}{2},\qquad
\dd x=\frac{2s}{(\xi-\eta)^2}T^t\binom{-d\xi}{\dd\eta}.
\]
Put $A=H(\dd\xi,\dd\xi)/(\xi-\eta)$ and $B=H(\dd\eta,\dd\eta)/(\xi-\eta)$. They are positive since $\xi-\eta=2s/\sigma>0$, but could depend on both $\xi$ and $\eta$. As $H(\dd\xi,\dd\eta)=0$, we compute
\begin{equation}\label{eq:closed}
H^{-1}\dd x=\frac{1}{2s}
\binom{\dd\xi/A+\dd\eta/B}{-\xi\dd\xi/A-\eta\dd\eta/B}.
\end{equation}
Since $k$ is K\"ahler, $H^{-1}$ is a Hessian and both one-forms are closed. That is, \[\partial_\eta(1/A)=\partial_\xi(1/B) \text{ and } \xi\partial_\eta(1/A)=\eta\partial_\xi(1/B).\] As $\xi\ne\eta$, both derivatives vanish. By convexity, each level line of $\xi$ or $\eta$ meets the domain in a connected set, so $A=A(\xi)$ and $B=B(\eta)$. Conversely, for such $A,B$ the one-forms in \eqref{eq:closed} are closed. Thus, $H^{-1}$ is a Jacobian and, by symmetry, a Hessian.

Next, by \eqref{eq:AB} and $\sigma=2s/(\xi-\eta)$, the angular block of $g$ is
\begin{equation}\label{eq:Hhat}
\widehat H=\frac{1}{\xi-\eta}T^t\begin{pmatrix}A&0\\0&B\end{pmatrix}T .
\end{equation}
This gives \eqref{eq:ortho}. Since $\dd \mu=T^t(\dd\xi,\dd\eta)^t/(2s)$, the first term in \eqref{eq:ortho} is $\dd \mu^t\widehat H^{-1}\dd \mu$. Furthermore,
\[
\widehat H^{-1}\dd \mu=\frac{1}{2s}
\binom{-d\xi/A+\dd\eta/B}{\xi\dd\xi/A-\eta\dd\eta/B},
\]
which is \eqref{eq:closed} with the sign of $\dd\xi$ reversed. These one-forms are again closed, so $\widehat H^{-1}$ is a Hessian in the coordinates $\mu$. By \eqref{eq:toric}, $g$ is K\"ahler for the indicated form. Finally,
\[
\det\frac{\partial(\mu_1,\mu_2)}{\partial(\tau,\sigma)}
=-\frac{(\xi-\eta)^4}{16s^4}<0 .
\]
As we have kept the same angles, the negative sign of the Jacobian gives the opposite orientation.
\end{proof}

\begin{remark}\label{rem:hamiltonian}
In the terminology of \cite{ACGH}, $f\omega_g-(s/\sigma^3)\omega_k$ is a Hamiltonian $2$-form for $g$ and its eigenvalues are $\xi$ and $\eta$. The trace-free part comes from the K\"ahler metric $k$. In the orthotoric case of Theorem~\ref{thm:C}, the trace is twice the soliton potential.
\end{remark}

We return to the soliton. By \eqref{eq:xieta}, $f=(\xi+\eta)/2=s\mu_2$ is affine in the new moment coordinates. By \eqref{eq:ELG} and \eqref{eq:AB}, $A=y(E+L)$ and $B=y(E-L)$. The soliton equation now determines the profiles $A$ and $B$.

\begin{lemma}\label{lem:separate}
For a GRS of pencil type with $s$ constant and $G=E$, we have, for some $q_0\in \mathbb{R}$,
\begin{equation}\label{eq:ode}
A'(t)-\tfrac12 A(t)=Q(t),\qquad B'(t)-\tfrac12 B(t)=-Q(t),\qquad
Q(t)=\frac{(4\lambda-C_0)t-\lambda t^2}{2s^2}+q_0.
\end{equation}

\end{lemma}

\begin{proof}
Since $E_f=(E+K)/2$ by \eqref{eq:EL}, differentiating $A+B=2yE$ at fixed $y$ gives
\[
A'(\xi)-\tfrac12 A(\xi)+B'(\eta)-\tfrac12 B(\eta)
=yK=Q(\xi)-Q(\eta),
\]
where we used $2y=\xi-\eta$ and $2f=\xi+\eta$. Independence of $\xi,\eta$ gives \eqref{eq:ode} after adjusting the additive constant $q_0$ in $Q$.
\end{proof}

The operator $\mathfrak p\mapsto\mathfrak p'-\mathfrak p/2$ is invertible on polynomials of degree at most two. Thus, both solutions of \eqref{eq:ode} extend to the real line and have the form
\begin{equation}\label{eq:profiles}
A(t)=a_0 e^{t/2}+\mathfrak p(t),\qquad
B(t)=b_0 e^{t/2}-\mathfrak p(t),\qquad
\mathfrak p(t)=\frac{\lambda}{s^2}t^2+p_1t+p_0.
\end{equation}
The corresponding ordinary differential equations for toric generalized K\"ahler--Ricci solitons admitting a Hamiltonian $2$-form were derived in \cite[\S3.3, Proposition~3.17, and Lemma~3.18]{LTF}. In the notation used there, the metric \eqref{eq:ortho} has coordinates $(x,y)=(\xi,\eta)$, profiles $4s^2 A,4s^2 B$, and angles $(t_{\rm LTF},s_{\rm LTF}) =(\theta_2,\theta_1)/(2s)$.

\begin{proof}[Proof of Theorem~\ref{thm:C}]
We apply Proposition~\ref{prop:interior} on a regular pencil chart. If $|df|_g^2$ is a function of $f$, then $\dd|df|_g^2\wedge\dd f=0$ on the chart and, by analyticity, on the connected moment domain. Thus, $f$ is leafwise transnormal. Since $\dd\sigma\wedge\dd f\ne0$ on the chart by \eqref{eq:ray}, local conformal flatness follows from \cite[Theorem~1.2]{RT}, which applies for every sign of $\lambda$. This proves (ii).

If $s$ is constant, then $\sigma$ and $\tau$ are independent affine functions. Thus, $\Ric_g$ is $J$-invariant by Lemma~\ref{lem:conformal}. The affine identities and the scalar products in \eqref{eq:AB} extend by analyticity to the connected moment domain, since $\sigma>0$ and the profiles in \eqref{eq:profiles} are entire. For fixed moment coordinates, the $\dd\theta_i$ agree on overlaps since they are dual to the torus generators and annihilate the orthogonal complement of the orbits. Hence Lemma~\ref{lem:opposite} on convex subcharts gives a single K\"ahler form $\sum_i\dd\mu_i\wedge\dd\theta_i$, proving (i).
\end{proof}

The following example shows why the shrinking assumption matters in the next section.

\begin{example}[Steady solitons on $\C^2$]\label{ex:taubnut}
For constants $p_1,\gamma>0$, let
\[
A(t)=p_1t,\qquad B(t)=-p_1\big(t+\gamma e^{(t+\gamma)/2}\big).
\]
These are of the form \eqref{eq:profiles} with $\lambda=a_0=p_0=0$ and are positive for $t>0$ and $t<-\gamma$, respectively. On $(0,\infty)\times(-\infty,-\gamma)$, the metric \eqref{eq:ortho} and $f=(\xi+\eta)/2$ give the steady soliton in \cite[Corollary~1.5 and \S6.2]{AC}, up to scaling and a linear change of angles. In the notation there, take $a=\gamma/4$ and $(\xi_1,\xi_2)=-(\xi,\eta)/\gamma$. Thus, $g$ extends to a complete K\"ahler GRS on $\C^2$. By Lemma~\ref{lem:opposite}, $k=\sigma^2g$ is K\"ahler for the opposite orientation on the principal part. Since
\[
(\xi-\eta)^2=4s^2\mu_2^2-8s\mu_1\ge\gamma^2
\]
in the global moment coordinates \eqref{eq:oppositemoments}, $\sigma=2s/(\xi-\eta)$ extends smoothly and positively. The K\"ahler form of $k$ then extends by Lemma~\ref{lem:kahler-extension}.

By \eqref{eq:ham}, \eqref{eq:AB}, and \eqref{eq:ode}, the scalar curvature is
\[
S=\frac{\gamma s^2p_1}{\xi-\eta}\,e^{(\eta+\gamma)/2}.
\]
It attains its maximum only at the fixed point $(0,-\gamma)$. Every isometry fixes this point and preserves $\Hess_g f=-\Ric_g$. Now $f=s\mu_2$ is affine in the moment coordinates, increasing away from the corner along one edge and decreasing along the other. By the quadratic expansion of the moment map in the proof of Lemma~\ref{lem:vertex}, applied to $g$, the positive and negative eigenspaces of $\Hess_g f$ are therefore both two-dimensional. The faithful isotropy representation embeds $\Isom_0(M,g)$ in $SO(2)\times SO(2)$, so the given torus is the full identity component.

The only finite corner corresponds to a saddle point of $f$. For fixed $\xi$, $f\to-\infty$ as $\eta\to-\infty$, while $f=-\gamma/2$ along $(\xi,\eta)=(t,-\gamma-t)$ for all $t>0$. Thus, $f$ is neither bounded below nor proper.
\end{example}

\section{Complete GSRS}\label{sec:compact}

By Theorem~\ref{thm:B} and Proposition~\ref{prop:leafwise}, it suffices to exclude pencils when $\sigma$ is non-constant. Since $\xi+\eta=2f$, properness of $f$ makes the image of $(\xi,\eta)$ closed. The separated equations give a rectangle, and the lower bound for $f$ guarantees at least two finite corners at which to compare the smoothness conditions.

\subsection{Exclusion of the pencil case}

Under the hypotheses of Theorem~\ref{thm:A}, suppose that $\dd f\wedge\dd\sigma\ne0$ somewhere. By Proposition~\ref{prop:action}, the torus action admits a global moment map $x$ and the Weyl tensor of $g$ does not vanish identically. By analyticity and the density of $M_0$, choose a moment chart in $M_0$ on which both $\dd f\wedge\dd\sigma$ and the Weyl tensor are nowhere zero. Restrict to a relatively compact convex subchart. Theorem~\ref{thm:lines} gives the pencil case, and Theorem~\ref{thm:C}(i) then shows that $(\tau,\sigma)$ is an invertible affine change of $x$. This relation extends analytically to $M$, giving a single period lattice in the $(\tau,\sigma)$ coordinates.

Take $s>0$ and $A,B$ as in \eqref{eq:xieta} and Lemma~\ref{lem:opposite}. On $M$, put
\[
\xi=f+s/\sigma,\qquad \eta=f-s/\sigma.
\]
Since $A,B$ are analytic on $\R$ by \eqref{eq:profiles}, \eqref{eq:AB} extends to all of $M$ as
\begin{equation}\label{eq:global}
|d\xi|_k^2=(\xi-\eta)A(\xi),\qquad
|d\eta|_k^2=(\xi-\eta)B(\eta),\qquad
\langle\dd\xi,\dd\eta\rangle_k=0.
\end{equation}
This includes the singular orbits where $\xi,\eta$ cease to be coordinates.

\begin{lemma}\label{lem:ranges}
There are open intervals $I_\xi,I_\eta$ with $\inf I_\xi>\sup I_\eta$ such that
\[
(\xi,\eta)(M_0)=I_\xi\times I_\eta,\qquad
(\xi,\eta)(M)=\overline{I_\xi\times I_\eta}.
\]
If $M$ is compact, both intervals are bounded. Otherwise, $I_\xi=(r,\infty)$ and $I_\eta=(l,h)$ with $l<h<r$. Every finite corner is attained at a torus fixed point.
\end{lemma}

\begin{proof}
Put $\Pi=(\xi,\eta)$. Since $f=(\xi+\eta)/2$ is proper, so is $\Pi$. Indeed, $\Pi^{-1}(K)$ is closed in $f^{-1}([-R,R])$ for each compact $K\subset[-R,R]^2$. Thus, $\Pi(M)$ is closed. By \eqref{eq:xi}, $\dd\Pi$ has the same rank as $\dd x$, namely the orbit dimension. Hence \eqref{eq:global} and $\xi-\eta=2s/\sigma>0$ give
\[
\Pi(M_0)=\Pi(M)\cap\{(\xi,\eta): A(\xi)>0,\ B(\eta)>0,\ \xi>\eta\}.
\]
In the indicated open set, $\Pi(M_0)$ is relatively closed and, by the rank condition, open. Since $M_0$ is connected, its image is one component, say $(I_\xi\times I_\eta)\cap\{\xi>\eta\}$ for intervals of positivity $I_\xi,I_\eta$ of $A,B$, respectively.

Since $\Pi(M)$ is closed, continuity gives $\overline{\Pi(M_0)}=\Pi(M)$. This set misses the diagonal, so $\inf I_\xi>\sup I_\eta$ and $\Pi(M_0)=I_\xi\times I_\eta$. If $M$ is compact, both intervals are bounded. Otherwise, fixing $\xi$ and using the lower bound for $f$ gives $\inf I_\eta>-\infty$. Since $f$ is unbounded above, $\sup I_\xi=\infty$. At a finite corner both profiles vanish, so \eqref{eq:global} gives $\dd\Pi=0$. Hence, each point over the corner is fixed by the torus.
\end{proof}

Smoothness at each finite corner gives a basis of the same period lattice.

\begin{lemma}\label{lem:det}
Let $(\xi_0,\eta_0)$ be a finite corner. Then $\xi_0$ and $\eta_0$ are simple zeros of $A$ and $B$, respectively, and the covectors
\begin{equation}\label{eq:normals}
\frac{\dd\tau-\xi_0\dd\sigma}{s A'(\xi_0)},\qquad
\frac{\dd\tau-\eta_0\dd\sigma}{s B'(\eta_0)}
\end{equation}
form a lattice basis in the $(\tau,\sigma)$ moment frame. In particular,
\begin{equation}\label{eq:det}
\frac{\xi_0-\eta_0}{s^2|A'(\xi_0)B'(\eta_0)|}
\end{equation}
has the same value at all finite corners.
\end{lemma}

\begin{proof}
Choose primitive moment coordinates $a,b$ at a fixed point over $(\xi_0,\eta_0)$ as in Lemma~\ref{lem:vertex}. On the moment plane, $\xi,\eta$ are coordinates even at the corner by \eqref{eq:xi}. Differentiating $H(\dd\xi,\dd\eta)=0$ there and using \eqref{eq:jet} give $\xi_a\eta_a=\xi_b\eta_b=0$. Thus, after interchanging $a,b$ if necessary, $\dd\xi=\alpha\dd a$ and $\dd\eta=\beta\dd b$ at the corner, with $\alpha\beta\ne0$. Differentiating the remaining identities in \eqref{eq:global} gives
\[
2\alpha=(\xi_0-\eta_0)A'(\xi_0),\qquad 2\beta=(\xi_0-\eta_0)B'(\eta_0).
\]
Both zeros are simple. Since $\sigma(\xi-\eta)=2s$ and
\[
\sigma\dd\xi=\dd\tau-\xi\dd\sigma,\qquad
\sigma\dd\eta=\dd\tau-\eta\dd\sigma,
\]
the covectors in \eqref{eq:normals} are $\dd a,\dd b$. Their absolute determinant is the covolume of the lattice.
\end{proof}

\begin{proposition}\label{prop:exclude}
Under the hypotheses of Theorem~\ref{thm:A}, we have $\dd f\wedge\dd\sigma=0$ on $M$.
\end{proposition}

\begin{proof}
Suppose otherwise. Write $I_\eta=(l,h)$ and $r=\inf I_\xi$, so $l<h<r$ by Lemma~\ref{lem:ranges}. Comparing \eqref{eq:det} at $(r,l)$ and $(r,h)$ and canceling $|A'(r)|$ gives
\begin{equation}\label{eq:endpoints}
\frac{r-l}{B'(l)}=\frac{r-h}{-B'(h)} .
\end{equation}
Here $B'(l)>0>B'(h)$ since the roots are simple and $B>0$ on $I_\eta$.

\emph{The compact case.} Equation \eqref{eq:endpoints} also holds with $R=\sup I_\xi$ in place of $r$. Thus, $(t-l)/(t-h)$ takes the same value at $r$ and $R$, contradicting strict monotonicity for $t>h$.

\emph{The non-compact case.} There are only two finite corners. We use $S\ge0$ to show that $B'$ is concave. By $2f=\xi+\eta$ and \eqref{eq:global},
\[
|df|_g^2=s^2\frac{A(\xi)+B(\eta)}{\xi-\eta}.
\]
Since $p_1=C_0/s^2$ by \eqref{eq:ode}, the polynomial terms in \eqref{eq:ham} cancel, giving
\begin{equation}\label{eq:S}
S=-s^2\,\frac{a_0e^{\xi/2}+b_0e^{\eta/2}}{\xi-\eta}.
\end{equation}
As $\xi\to\infty$ with $\eta$ fixed, $S\ge0$ gives $a_0\le0$, while $A>0$ gives $a_0\ge0$. Hence $a_0=0$ and $b_0\le0$. Thus, $B'''(t)=b_0e^{t/2}/8\le0$, so $B'$ lies above its chord and
\[
0=B(h)-B(l)=\int_l^h B'(t)\dd t
\ \ge\ \frac{h-l}{2}\big(B'(l)+B'(h)\big).
\]
Yet \eqref{eq:endpoints} gives $B'(l)>-B'(h)$ since $l<h<r$.
\end{proof}

\begin{remark}\label{rem:corners}
In Example~\ref{ex:taubnut}, $S>0$ and $B'$ is strictly concave, but $I_\eta=(-\infty,-\gamma)$ leaves only one finite corner. For the incomplete shrinker in Subsection~\ref{ss:vertex}, $f$ attains its minimum but is not proper. The $(\xi,\eta)$-image of $\{f<\varepsilon\}$ omits the boundary segment $\xi+\eta=2\varepsilon$. In Theorem~\ref{thm:D}, the adjacent normals at the two finite corners generate sublattices of different indices, so the determinant \eqref{eq:det} takes different values there. In all three cases we lose the comparison \eqref{eq:endpoints}.
\end{remark}

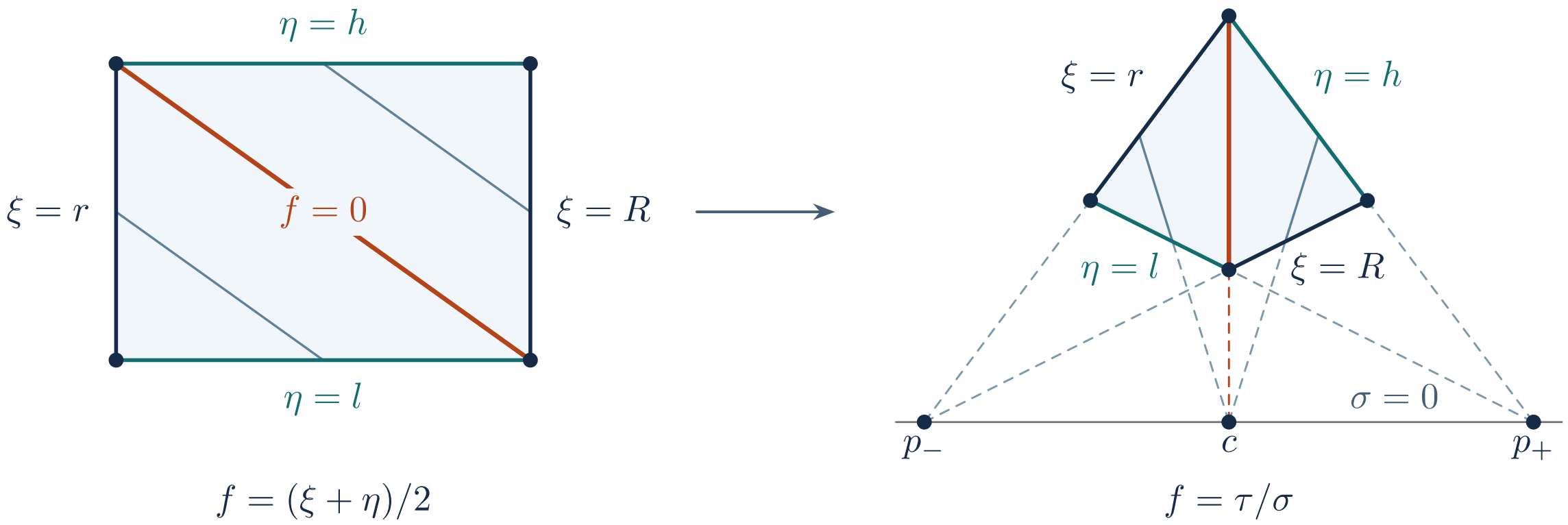
\begin{figure}[!htb]
\centering
\begin{tikzpicture}[toric diagram,scale=0.98]
  \begin{scope}[shift={(0,.61)}]
    \fill[toricFill] (-2.04,0) rectangle (2.04,2.92);
    \draw[level line] (-2.04,1.46)--(0,0) (0,2.92)--(2.04,1.46);
    \draw[chosen level] (-2.04,2.92)--(2.04,0);
    \draw[xi edge] (-2.04,0)--(-2.04,2.92) node[midway,left=3pt] {$\xi=r$};
    \draw[xi edge] (2.04,0)--(2.04,2.92) node[midway,right=3pt] {$\xi=R$};
    \draw[eta edge] (-2.04,0)--(2.04,0) node[midway,below=2pt,text=toricTeal] {$\eta=l$};
    \draw[eta edge] (-2.04,2.92)--(2.04,2.92) node[midway,above=2pt,text=toricTeal] {$\eta=h$};
    \foreach \a in {-2.04,2.04} \foreach \b in {0,2.92}
      \node[toric point] at (\a,\b) {};
    \node[fill=toricFill,inner sep=2pt,text=toricLevel] at (0,1.46) {$f=0$};
  \end{scope}
  \draw[toricAxis,-{Stealth[length=6pt]},line width=.75pt] (3.68,2.07)--(5.04,2.07);
  \begin{scope}[shift={(8.92,0)}]
    \coordinate (M) at (-3,0);
    \coordinate (N) at (3,0);
    \coordinate (L) at ({-15/11},{24/11});
    \coordinate (R) at ({15/11},{24/11});
    \coordinate (T) at (0,4);
    \coordinate (B) at (0,1.5);
    \draw[black!58,line width=.5pt] (-3.28,0)--(3.28,0);
    \draw[line extension] (M)--(L) (M)--(B) (N)--(B) (N)--(R);
    \foreach \m in {-.3125,.3125} \draw[line extension] (0,0)--({1.9*\m},1.9);
    \draw[line extension,draw=toricLevel] (0,0)--(B);
    \fill[toricFill] (L)--(T)--(R)--(B)--cycle;
    \begin{scope}
       \clip (L)--(T)--(R)--(B)--cycle;
       \foreach \m in {-.3125,.3125} \draw[level line] (0,0)--({4*\m},4);
       \draw[chosen level] (0,0)--(T);
    \end{scope}
    \draw[xi edge] (L)--(T) node[midway,above left=0pt] {$\xi=r$};
    \draw[xi edge] (B)--(R);
    \node[fill=white,inner sep=1pt] at (1.07,1.51) {$\xi=R$};
    \draw[eta edge] (T)--(R) node[midway,above right=0pt,text=toricTeal] {$\eta=h$};
    \draw[eta edge] (L)--(B);
    \node[fill=white,inner sep=1pt,text=toricTeal] at (-1.07,1.51) {$\eta=l$};
    \foreach \P in {M,N,L,R,T,B} \node[toric point] at (\P) {};
    \node[toric point] at (0,0) {};
    \node[below] at (0,0) {$c$};
    \node[below] at (M) {$p_-$};
    \node[below] at (N) {$p_+$};
    \node[above,text=toricAxis] at (1.63,0) {$\sigma=0$};
  \end{scope}
  \node at (0,-.78) {$f=(\xi+\eta)/2$};
  \node at (8.92,-.78) {$f=\tau/\sigma$};
\end{tikzpicture}
\caption{The hypothetical compact pencil. Parallel levels map to rays through $c$, the midpoint of $p_-$ and $p_+$.}
\label{fig:poles}
\end{figure}
\begin{remark}\label{rem:polygon}
In the compact case, there is also a geometric obstruction. The inverse map $(\tau,\sigma)=s(\xi+\eta,2)/(\xi-\eta)$ takes $[r,R]\times[l,h]$ onto the moment polygon of $k$ by Lemma~\ref{lem:ranges}. Since $f=(\xi+\eta)/2=\tau/\sigma$, parallel levels become a pencil through $c=(0,0)$ (Figure~\ref{fig:poles}). The lines $\tau+s=r\sigma$ and $\tau+s=R\sigma$ containing two opposite sides meet at $p_-=(-s,0)$. Similarly, the other two edge lines meet at $p_+=(s,0)$. Yet every Delzant quadrilateral has a pair of parallel sides. Indeed, in a suitable basis its successive primitive normals are $(1,0),(0,1),(-1,i),(j,-1)$. The determinant condition gives $1-ij=1$, so either $i=0$ or $j=0$.
\end{remark}

\subsection{Identification of the GSRS}

\begin{proof}[Proof of Theorem~\ref{thm:A}]
\emph{Constant conformal factor.} This is the K\"ahler classification \cite[Theorem~1.1 and Table~1]{LiWang}, building on \cite{CCD,CDS,Tian90,TZ1,TZ2}.

\emph{Non-constant conformal factor.} By Proposition~\ref{prop:exclude} and Theorem~\ref{thm:B}, $f$ is leafwise transnormal. Proposition~\ref{prop:leafwise} identifies $g$ and gives the assertions about $\Isom_0(M,g)$. Since $U(2)$ has rank two, the given two-torus is a maximal torus of $\Isom_0(M,g)$ and hence conjugate to the diagonal torus of $U(2)$. If $J$ induced the K\"ahler orientation of $g$, Proposition~\ref{prop:action} would make $k$ a constant multiple of $g$, a contradiction.

Both solitons admit a conformally K\"ahler structure $J_-$ of the opposite orientation, necessarily equal to $\pm J$ by Proposition~\ref{prop:action}. For Koiso--Cao, use inversion in the fibers of the first Hirzebruch surface \cite{Maschler08}, \cite[\S26, (53)--(54)]{DerdRS}. For FIK, reverse the complex structure on the fibers of $\mathcal O(-1)\to\CP^1$ and keep it on the horizontal planes. If $q$ is the positive horizontal warping function, $q^{-4}g$ is K\"ahler for $J_-$ and extends across the zero section \cite[discussion after Proposition~3.4]{DRT}.
\end{proof}

\subsection{Characterizations of symmetry enhancement}
Local conditions on the soliton also characterize symmetry enhancement.

\begin{corollary}\label{cor:equiv}
Let $(M^4,g,f)$ be a complete non-rigid GSRS with $g=\sigma^{-2}k$, where $k$ is K\"ahler with respect to $J$ and $\sigma$ is non-constant. The following are equivalent.
\begin{enumerate}
\item $g$ admits an effective isometric $T^2$-action.
\item $\dd f\wedge\dd\sigma=0$.
\item $f$ is leafwise transnormal.
\item $\Ric_g$ is $J$-invariant.
\item $\Isom_0(M,g)$ acts with cohomogeneity one.
\item Up to isometry and scaling, $g$ is Koiso--Cao or FIK.
\item At some point of $M$, there exist two linearly independent commuting germs of Killing fields.
\end{enumerate}
Moreover, under any of these conditions,
\[
\sigma^{-1}=af+b
\]
for some constants $a\ne0$ and $b$.
\end{corollary}

\begin{proof}
By Proposition~\ref{prop:exclude} and Theorem~\ref{thm:B}, (i) implies (ii) and (ii) implies (iii). Proposition~\ref{prop:leafwise} gives both (v) and (vi) from (iii). Conversely, (vi) implies (i), while (v) implies (ii) since both $f$ and $\sigma$ are constant on the principal orbits by Proposition~\ref{prop:action}.

Clearly, (i) implies (vii). Conversely, extend the two germs in (vii) to the universal cover as in Subsection~\ref{ss:symmetries}. Their extensions commute and generate a subgroup whose closure in the compact isometry group is a torus of dimension at least two. Thus, Proposition~\ref{prop:exclude} gives $\dd f\wedge\dd\sigma=0$ on the universal cover, and hence on $M$.

Suppose that (iv) holds. By Lemma~\ref{lem:conformal},
\[
V_1=J\nabla_k\sigma,\qquad V_2=J\nabla_k(\sigma f)
\]
are Killing fields for $k$. Since $V_1\sigma=0$, $V_1$ is also Killing for $g$ and hence preserves $f$ by Proposition~\ref{prop:action}. Thus, the two Hamiltonians Poisson commute, so $[V_1,V_2]=0$ and $V_2\sigma=0$. In particular, $V_2$ is also Killing for $g$. If (ii) failed, the two fields would be independent at some point, giving (vii) and hence (ii), a contradiction.

Conversely, assume (vi). As in the proof of Proposition~\ref{prop:leafwise}, the isotropy circle at a regular point of $f$ fixes $\operatorname{span}\{\nabla_g f,J\nabla_g f\}$ pointwise and rotates its orthogonal complement. Both $J$ and the soliton complex structure $J_+$ preserve this splitting. By isotropy and $J_+$-invariance, $\Ric_g$ is a multiple of $g$ on each plane with no mixed terms. Thus, (iv) holds.

Finally, by (ii), $\tau=\sigma f$ is locally a function of $\sigma$ wherever $\dd\sigma\ne0$. By (iv) and Lemma~\ref{lem:conformal}, both are Killing potentials. Thus, $0=(\Hess_k\tau)^-=\tau''(\dd\sigma\otimes\dd\sigma)^-$, so $\tau=A\sigma+B$ locally, as in \cite[Proposition~3.1]{Maschler08}. By analyticity this relation holds on $M$, and $B\ne0$ since $f$ is non-constant. Dividing by $\sigma$ gives the assertion.
\end{proof}

\begin{corollary}\label{cor:both}
Under the hypotheses of Theorem~\ref{thm:A}, the following hold.
\begin{enumerate}
\item For Wang--Zhu and BCCD, $k$ is a constant multiple of $g$ and $J=\pm J_+$, where $J_+$ is the soliton complex structure.
\item If $M$ is non-compact, then $k$ is complete if and only if $\sigma$ is constant.
\end{enumerate}
\end{corollary}

\begin{proof}
\emph{(i)} By Theorem~\ref{thm:A}, $\sigma$ is constant, so both $J$ and $J_+$ are parallel. If they induced opposite orientations, they would commute and the eigenbundles of $JJ_+$ would give a parallel splitting into real two-planes. In the non-compact case, this would imply rigidity by Subsection~\ref{ss:symmetries}. In the closed case, the universal cover would be a product of two compact shrinking surfaces, both Einstein with the same constant. Thus, the orientations agree, and Proposition~\ref{prop:action} gives $J=\pm J_+$.

\emph{(ii)} Suppose that $\sigma$ is non-constant. By Corollary~\ref{cor:equiv}, $\sigma^{-1}=af+b$. Since $f$ grows quadratically along any unit speed minimizing $g$-geodesic ray $\gamma$ by \cite[Theorem~1.1]{CaoZhou}, we have $a>0$ and
\[
L_k(\gamma)=\int_0^\infty\frac{\dd t}{af(\gamma(t))+b}<\infty.
\]
As $\gamma$ escapes every compact set, $k$ is incomplete. The converse is immediate.
\end{proof}

\section{Pencils at fixed points and on orbifolds}\label{sec:model}

The obstruction in Section~\ref{sec:compact} comes from comparing two corners. What does smoothness at a single corner imply? We first answer this question for any sign of $\lambda$, then use the same boundary conditions at two corners to prove Theorem~\ref{thm:D}.

\subsection{Rigidity and realization at a labeled vertex}\label{ss:vertex}

Fix a vertex $v$ of a labeled polygon $P$ and use the defining functions $a,b$ of the adjacent edges as moment coordinates. We consider germs at $v$ of toric conformally K\"ahler GRS of pencil type with $f$ non-constant. The labels and the order of the two edges are fixed, and a germ is specified by $H,\sigma,f$ in these coordinates.

By Lemma~\ref{lem:vertex}, \eqref{eq:euler} extends analytically across the axes. Since $\sigma(v)>0$, the center $c=(c_a,c_b)$ differs from $v$. Interchanging the edges if necessary, assume $c_a\ne0$. Then
\begin{equation}\label{eq:m}
m=\frac{b-c_b}{a-c_a},\qquad m_v=\frac{c_b}{c_a},\qquad f=F(m)
\end{equation}
for an analytic function $F$ near $m_v$. We normalize, by translating $f$ and rescaling $g$ with $k$ fixed,
\begin{equation}\label{eq:norm}
f(v)=0,\qquad \sigma(v)=|c_a|, \qquad F_1=F'(m_v).
\end{equation}

The local theory of toric steady K\"ahler solitons in complex dimension two allows an arbitrary real-analytic function of one variable as initial data \cite[Corollary~5]{BryantToric}. For a pencil, four numbers usually suffice.

\begin{theorem}\label{thm:vertex}
The normalized vertex data $(c_a,c_b,F_1,\lambda)$ occur if and only if $c_a c_b F_1\ne0$. For each such choice there is exactly one germ with $J$-invariant Ricci tensor. It is orthotoric K\"ahler for the opposite orientation. It is the only germ with these data unless
\[
c_a+c_b=0 \qquad\text{or}\qquad c_a=c_b\ \text{ and }\ \lambda=0 .
\]
\end{theorem}
We begin with the necessity of $c_ac_bF_1\ne0$.
\begin{lemma}\label{lem:admissible}
We have $F_1\ne0$, and neither edge line through $v$ contains $c$.
\end{lemma}

\begin{proof}
By \eqref{eq:jet} and \eqref{eq:Z}, $Z(v)=(-1,-1)$. If $F_1=0$, the first non-zero term of $f$ is a multiple of $(pa+rb)^j$ with $(p,r)\ne(0,0)$ and $j\ge2$ by \eqref{eq:m}. Evaluating \eqref{eq:hamZ} at $v$ gives $C_0=4\lambda$. Thus, the terms of degree $j-1$ come only from $2(af_{aa}+bf_{bb}+f_a+f_b)$, giving
\[
(pa+rb)^{j-2}\big\{p(jp+r)a+r(p+jr)b\big\}=0 .
\]
Since $j\ge2$, this forces $p=r=0$, a contradiction.

For the labeled defining function $\ell$ of an edge, we have
\begin{equation}\label{eq:boundary}
H(\dd\ell,\cdot)=0\ \text{ on the edge},\qquad
H(\dd\ell,\dd\ell)=2\ell+O(\ell^2)
\end{equation}
by \cite[Proposition~1]{ACGT}, \cite[\S1.2, Proposition~1]{ACG2}. If $c_b=0$, then along $b=0$,
\[
f=0,\qquad f_b=F_1/(a-c_a),\qquad \sigma^2=(a-c_a)^2
\]
by \eqref{eq:m}, \eqref{eq:euler}, and \eqref{eq:norm}. Now \eqref{eq:boundary} gives $Z^b=-1$ and $\tr(H D^2 f)=0$ there. Hence \eqref{eq:hamZ} gives $4\lambda-C_0=2F_1(a-c_a)$ along the edge, contradicting $F_1\ne0$.
\end{proof}

\begin{proof}[Proof of Theorem~\ref{thm:vertex}]
\emph{Reduction to the affine case.}
Although $f$ is critical at the fixed point, it is a coordinate on the moment plane near $v$. Indeed, by Lemma~\ref{lem:admissible},
\begin{equation}\label{eq:pr}
(p,r):=(f_a,f_b)_v=\frac{F_1}{c_a^2}(c_b,-c_a),\qquad pr\ne0 .
\end{equation}
Thus, the coordinates $(f,y)$ in \eqref{eq:ray} extend to $v$. Put $y_v=y(v)$. By \eqref{eq:jet} and \eqref{eq:ELG},
\[
\dd E_v=\frac{2}{y_v^2}(p^2\dd a+r^2\dd b),\qquad
E_y(v)=\frac{2F_1^2c_b(c_a+c_b)}{y_v^3c_a^3},
\]
where we used $\partial_y(a,b)|_v=c/y_v$ at fixed $f$. Also, \eqref{eq:hamZ} gives
\begin{equation}\label{eq:vertexK}
y_v^2 K(0)=2(p+r),\qquad S(v)=C_0=4\lambda-2c_a^2(p+r).
\end{equation}
Thus, $E_y(v)=0$ precisely when $c_a+c_b=0$, while $K\equiv0$ precisely when $c_a=c_b$ and $\lambda=0$. Outside these two cases, Proposition~\ref{prop:interior} on a nearby interior chart forces $\sigma$ and $\tau$ to be affine, so $\Ric_g$ is $J$-invariant.

\emph{Determination of the orthotoric germ.}
Assume now that $\Ric_g$ is $J$-invariant, allowing either exceptional case. Then $\sigma$ and $\tau$ are affine. By \eqref{eq:q}, $w=q=0$, so we can arrange $G=E$ as in Subsection~\ref{ss:separate}. Differentiating $H(\dd y,\dd y)=H(\dd f,\dd f)$ at $v$ gives $y_a(v)=\pm p$ and $y_b(v)=\pm r$. The signs differ since $\dd y_v$ and $\dd f_v$ are independent. As $c_a p+c_b r=0$ and $c_a y_a(v)+c_b y_b(v)=y_v$, we obtain
\[
c_a y_a(v)=c_b y_b(v)=y_v/2,\qquad y_v=2|c_a p|.
\]
The first jets of $\sigma=s/y$ and $\tau=\sigma f$ therefore give
\begin{equation}\label{eq:affine}
\sigma=|c_a|\left(1-\frac{a}{2c_a}-\frac{b}{2c_b}\right),\qquad
\tau=|c_a|(pa+rb),\qquad s=2|F_1c_b|.
\end{equation}

Let $\ell_\xi=a$ if $c_ap>0$ and $\ell_\xi=b$ otherwise, and let $\ell_\eta$ be the other coordinate. Put $c_\xi=\ell_\xi(c)$ and $c_\eta=\ell_\eta(c)$. By \eqref{eq:xi} and \eqref{eq:affine}, $\xi_v=-\eta_v=y_v$ and
\begin{equation}\label{eq:edges}
\ell_\xi=c_\xi\sigma(\xi-\xi_v)/s,\qquad
\ell_\eta=-c_\eta\sigma(\eta-\eta_v)/s .
\end{equation}
Thus, the corner calculation in Lemma~\ref{lem:det}, applied on the covering chart, gives
\begin{equation}\label{eq:slopes}
A(\xi_v)=B(\eta_v)=0,\qquad
A'(\xi_v)=1/c_\xi,\qquad B'(\eta_v)=-1/c_\eta .
\end{equation}
In \eqref{eq:ode}, the quadratic coefficient of $Q$ is fixed and
$Q(\xi_v)=1/c_\xi$, $Q(\eta_v)=1/c_\eta$. Since $\xi_v\ne\eta_v$, this determines $Q$, hence $A,B$ and $H$. By Lemma~\ref{lem:opposite}, $g$ is orthotoric for the opposite orientation. The formulas \eqref{eq:affine} and \eqref{eq:AB} extend by analyticity throughout the connected interior moment domain containing the germ, since the profiles \eqref{eq:profiles} are entire. In particular, they continue across $a=c_a$ where $m$ is undefined.

\emph{Realization.}
Conversely, prescribe $c_a,c_b,F_1,\lambda$ with $c_a c_b F_1\ne0$. Define $\sigma,\tau,s$ by \eqref{eq:affine}, solve \eqref{eq:ode} with the polynomial and initial values just determined, and define $H$ by \eqref{eq:AB}. Then
\[
f=\frac{\tau}{\sigma}
=\frac{F_1(m-m_v)}{1+\frac{c_a}{2c_b}(m-m_v)} .
\]
Equations \eqref{eq:edges} and \eqref{eq:slopes} give $A,B>0$ in the interior near $v$. We check smoothness in the original coordinates and the soliton equation in the opposite K\"ahler coordinates.

Take $I''=1/A$, $N''=1/B$ and put $U=\sigma(I(\xi)+N(\eta))/(2s)$. Since $\sigma\xi,\sigma\eta,\sigma$ are affine, the terms containing $I',N'$ cancel upon differentiating twice. Thus,
\[
D^2U=\frac1{\xi-\eta}\left(\frac{\dd\xi^2}{A}+
\frac{\dd\eta^2}{B}\right)=H^{-1}.
\]
The simple poles of $I''$ and $N''$ have residues $c_\xi$ and $-c_\eta$, respectively. Integrating twice and using \eqref{eq:edges} gives
\begin{equation}\label{eq:vertexU}
U=\tfrac12(a\log a+b\log b)+U_0
\end{equation}
with $U_0$ analytic. On the covering chart the logarithmic terms give the Euclidean metric in polar radii $\sqrt{2a},\sqrt{2b}$ and dual angles $\theta_a,\theta_b$. With $H_0=2\operatorname{diag}(a,b)$,
\[
H-H_0=-H_0D^2U_0(\id+H_0D^2U_0)^{-1}H_0 .
\]
Hence the angular correction is quadratic in the smooth forms $a\dd\theta_a,b\dd\theta_b$. These vanish at the origin, as do $\dd a,\dd b$ in the moment correction. Thus, $k$ extends smoothly, remains positive near $v$, and descends under the local group. Lemma~\ref{lem:kahler-extension} extends the K\"ahler forms of $k$ and $g$ across the divisors.

In the coordinates $\mu$ of \eqref{eq:oppositemoments}, $g$ is K\"ahler with $\det\widehat H=AB$ and $f=s\mu_2$. Writing $Q(t)=-\lambda t^2/(2s^2)+q_1t+q_0$, we get from \eqref{eq:ode} and \eqref{eq:Hhat}
\[
\widehat H\dd_\mu(f-\log\det\widehat H)
=\frac{2s}{\xi-\eta}
\binom{-\eta Q(\xi)+\xi Q(\eta)}{-Q(\xi)+Q(\eta)}
=2\lambda\mu+2s\binom{q_0}{-q_1}.
\]
The left-hand side is $2Z$ for the K\"ahler background $g$ with conformal factor one. Since $f$ is affine in $\mu$, \eqref{eq:flat} holds, $\Lambda=0$, and $\Phi=-\lambda$. Differentiating gives \eqref{eq:vf}, and $-2Z(f)$ has the form \eqref{eq:hamZ}. Proposition~\ref{prop:field} gives the soliton equation in the interior, hence everywhere by smoothness. Finally, $\Ric_g$ is $J$-invariant since $\sigma$ is affine in $(a,b)$.
\end{proof}

\emph{A smooth incomplete shrinker.}
Take $(c_a,c_b,F_1,\lambda)=(1,-2,-1,4)$ at a smooth vertex $v$ in Theorem~\ref{thm:vertex}. By \eqref{eq:affine}, $\sigma=1-a/2+b/4$ and $\sigma f=2a+b$. Since $g_v=k_v$, the quadratic expansion in the proof of Lemma~\ref{lem:vertex} gives eigenvalues $2,1$ for $\Hess_g f$ at $v$ and hence $2,3$ for $\Ric_g$, each with multiplicity two. Thus, $\Ric_g>0$ nearby and $f$ has a strict minimum at $v$.

Differentiating \eqref{eq:ham} gives $\dd S=2\Ric_g(\nabla_g f,\cdot)$. Hence $\Hess_g S$ has eigenvalues $8,6$ at $v$, so $g$ is non-rigid and $v$ is an isolated minimum of $S$. Every local Killing field near $v$ vanishes there, and its skew-symmetric derivative preserves both Ricci eigenplanes. Since a Killing field is determined by its first jet, the torus generators span the local Killing algebra. For small $\varepsilon>0$, the component $U$ of $\{f<\varepsilon\}$ containing $v$ is relatively compact and $T^2$-invariant. Thus, $g|_U$ is incomplete and $\Isom_0(U,g)=T^2$.

\subsection{Exceptional vertex data}\label{ss:exceptions}

The two exceptions in Theorem~\ref{thm:vertex} have different geometric consequences. When $E_y(v)=0$, a second germ can occur, and it is rotationally symmetric on the covering chart. When $K\equiv0$, even a continuous family can have the same data.

\begin{theorem}\label{thm:twogerms}
Fix the data $(d,-d,F_1,\lambda)$ with $dF_1\ne0$. If $\lambda+dF_1\ne0$, there are exactly two normalized germs. One is orthotoric K\"ahler for the opposite orientation and the other is rotationally symmetric on the covering chart. They are non-isometric. If $\lambda+dF_1=0$, there is only the flat Gaussian germ.
\end{theorem}

\begin{proof}
Here $p=r=-F_1/d$ and $S(v)=4(\lambda+dF_1)$ by \eqref{eq:vertexK}. Interchanging the edges changes $(d,F_1)$ to $(-d,-F_1)$, so we may assume $d>0$. Replacing $(a,b,k,\sigma,g)$ by $(a/d,b/d,k/d,\sigma/d,dg)$ leaves $F_1$ unchanged and replaces $\lambda$ by $\lambda/d$. Thus, it suffices to take $d=1$.

\emph{The product structure.}
By Theorem~\ref{thm:vertex}, it remains to determine the germs for which $\Ric_g$ is not $J$-invariant. Since $K(0)\ne0$, Proposition~\ref{prop:interior} gives $E_y=0$. Integrating \eqref{eq:EL} and \eqref{eq:crossy} along a ray yields
\[
L=E_f y/2+\varrho_1(f)/y,\qquad
G=(qE+2wK)y^2+\varrho_2(f).
\]
By \eqref{eq:ray} and \eqref{eq:ELG},
\[
H^{ij}=E n_i'n_j'-\frac Ly(n_i'n_j+n_i n_j')
+\frac G{y^2}n_i n_j .
\]
Thus, each entry is affine in $y^{-2}$ along the ray. Since $p=r\ne0$, the nearby interior levels join the two axes. By \eqref{eq:boundary}, $H^{ab}$ vanishes at both endpoints and hence along the whole segment. Also, $H^{aa}$ is affine in $(a-1)^2=n_a^2/y^2$. Its value and derivative with respect to $a$ along the segment at $a=0$ are $0$ and $2$. Arguing similarly for $H^{bb}$ gives
\[
H^{ab}=0,\qquad H^{aa}=2a-a^2,\qquad H^{bb}=2b+b^2 .
\]
Thus, $k$ is the product of surfaces of curvatures $1$ and $-1$ in \cite[\S4.2, (4.22)]{FT}.

\emph{The rotational germ.}
Put $x=1-a$, $z=1+b$. On the covering chart take
\[
\zeta=\frac{(\sqrt{1-x^2}\,e^{i\theta_a},\sqrt{z^2-1}\,e^{i\theta_b})}{x+z},
\qquad t=|\zeta|^2=\frac{z-x}{z+x}=\frac{m+1}{m-1}.
\]
Then $k=(x+z)^2|\dd\zeta|^2$, and \eqref{eq:euler} says that $f$ and $Q=\sigma/(x+z)$ depend only on $t$. Conversely, any rotational GRS $g=Q(t)^{-2}|\dd\zeta|^2$ with radial potential, $Q(0)=1/2$, $f(0)=0$, and sectional curvature
\[
\kappa=S(v)/12=(\lambda+F_1)/3
\]
at the origin gives the required data. Indeed, the soliton equation at the origin gives $f_t(0)=2(\lambda-3\kappa)=-2F_1$, and $t'(m_v)=-1/2$.

There is exactly one such rotational germ. Every candidate is analytic in $t$ by Lemma~\ref{lem:vertex}, hence also in the squared orbit radius $\rho=t/Q(t)^2$ since $\rho'(0)=4$. In this variable the metric takes the form
\[
\frac{\dd\rho^2}{4\rho h(\rho)}+\rho\,g_{S^3},
\qquad h(0)=1,\quad h'(0)=-\kappa .
\]
By \cite[Lemma~3.1 and (1.4)--(1.6)]{Hsu}, the analytic solution exists and is unique for all real $\lambda,\kappa$, with $n=3$, $\lambda_{\rm H}=-\lambda$, $f_{\rm H}=-f$, and $\mu_1=-\kappa$. The equation
\[
\frac{\dd}{\dd\rho}\log(t/\rho)=\frac{h(\rho)^{-1/2}-1}{\rho},
\qquad \lim_{\rho\to0}t/\rho=1/4
\]
fixes the radial coordinate. The potential is determined by \eqref{eq:soliton} and its value and gradient at the origin. The germ descends under the local group.

If $\kappa\ne0$, the orthotoric germ has $W_g(v)\ne0$ by the K\"ahler formula for the Weyl tensor \cite{AG,Besse}, whereas the rotational germ is conformally flat. If $\kappa=0$, the rotational germ is $g=4|\dd\zeta|^2$, $f=2\lambda t$. Now $\sigma=(x+z)/2$ and $\sigma f=\lambda(z-x)$ are affine, so this is precisely the germ of Theorem~\ref{thm:vertex}.
\end{proof}

We turn to the other exception. For $c_a=c_b$ and $\lambda=0$, \eqref{eq:vertexK} gives $C_0=0$. In this case the duality $(g,f)\mapsto(e^{-2f}g,-f)$ preserves the steady soliton equation \cite[Proposition~2.1 and (2.8)]{MaschlerDual}. Starting with the orthotoric germ of slope $-F_1$, its dual has slope $F_1$. We can interpolate between this dual and the orthotoric germ of slope $F_1$ by varying both the profiles and the conformal factor.

\begin{proposition}\label{prop:steadyfamily}
For every $dF_1\ne0$, the data $(d,d,F_1,0)$ admit a one-parameter family of pairwise non-isometric pointed steady germs. For every member except the orthotoric one, both alternatives of Theorem~\ref{thm:C} fail.
\end{proposition}

\begin{proof}
Write the functions in \eqref{eq:affine} as
\[
\delta=1-\frac{a+b}{2d},\qquad \sigma_0=|d|\delta,\qquad f=\frac{F_1(a-b)}{d\delta},\qquad s=2|dF_1|.
\]
Keep $y=s/\sigma_0$, $\xi=f+y$, $\eta=f-y$ fixed and put $y_v=2|F_1|$. For $u\in\R$, define
\begin{align*}
A_u(t)&=\frac2d\left((1-u)(e^{(t-y_v)/2}-1)+u(1-e^{-(t-y_v)/2})\right),\\
B_u(t)&=-A_u(t+2y_v),\qquad \varphi_u(f)=1-u+ue^{-f}.
\end{align*}
Let $\bar g_u$ be the K\"ahler metric \eqref{eq:ortho} with these profiles. Put
\[
k_u=\sigma_0^2\bar g_u,\qquad
\sigma_u=\sigma_0\varphi_u,\qquad
g_u=\sigma_u^{-2}k_u=\varphi_u^{-2}\bar g_u .
\]
The profiles satisfy \eqref{eq:slopes} for all $u$. Thus, the argument giving \eqref{eq:vertexU} yields smooth extension and positivity near $v$. The opposite K\"ahler form extends by Lemma~\ref{lem:kahler-extension}. Since $f$ is fixed and $\varphi_u(0)=1$, the vertex data are unchanged. At $u=0$ we recover the orthotoric germ. Replacing $F_1$ by $-F_1$ sends $(\xi,\eta)$ to $(-\eta,-\xi)$, so $A_1(t)=B_0(-t)$ and $B_1(t)=A_0(-t)$ identify the member at $u=1$ with the dual described above.

\emph{The steady equation.}
Suppress $u$ and apply Proposition~\ref{prop:field} with K\"ahler background $\bar g$ in the coordinates $\mu$ and conformal factor $\varphi$. The key identity is
\[
A(\xi)+B(\eta)=\frac4d\,h(f)\sinh\frac{y-y_v}{2},
\qquad h=e^{f/2}\varphi .
\]
Thus, writing $z=h'/h$ and differentiating at fixed $y$ gives
\begin{equation}\label{eq:steadyprofiles}
A'+B'=z(A+B),\qquad z'+z^2=\tfrac14 .
\end{equation}
Since $f=s\mu_2$ and $h''=h/4$, \eqref{eq:flat} holds with $Y=h$. By \eqref{eq:Hhat}, $\det\widehat H=AB$ and
\[
Z=\widehat H\dd_\mu\log\frac{h}{\sqrt{AB}}
=\frac{s}{\xi-\eta}T^t\binom{zA-A'}{zB-B'}
=s\binom{A'-zA}{0}.
\]
In particular, $Z(f)=0$, so \eqref{eq:hamZ} holds with $\lambda=C_0=0$. Also,
$\Lambda=z'\dd f\otimes\dd f$ and $\Phi=z'|df|_{\bar g}^2$ by \eqref{eq:phi}. Differentiating \eqref{eq:steadyprofiles} in $\xi$ gives $A''-zA'=z'(A+B)/2$. Hence, by \eqref{eq:Hhat},
\[
\dd Z=\frac{sz'}2\binom{B\dd\xi-A\dd\eta}{0}
=z'\big((\widehat H\dd f)\dd f-|df|_{\bar g}^2\dd\mu\big).
\]
This is \eqref{eq:vf}, proving the steady equation.

\emph{Distinguishing the germs.}
Since $\sigma_0$ and $\sigma_0 f$ are affine,
\[
D^2\sigma_u=ue^{-f}\sigma_0\dd f\otimes\dd f .
\]
Thus, (i) of Theorem~\ref{thm:C} fails for $u\ne0$. Also, $Z(f)=0$ gives $\Delta_{\bar g}f=2z|df|_{\bar g}^2$. Taking the trace of \eqref{eq:conformal} with background $\bar g$ gives
\[
S_{\bar g}=-4(z'+z^2)|df|_{\bar g}^2=-|df|_{\bar g}^2 .
\]
By the K\"ahler formula for the Weyl tensor, the half corresponding to $\bar g$ vanishes at $v$ and is non-zero at regular points. In particular, (ii) fails as well. For the other half, $p+r=0$ and \eqref{eq:jet} give $\Delta_k\sigma(v)=2(\sigma_a+\sigma_b)_v=-2\operatorname{sgn}d$. Since $S_g(v)=0$, the conformal scalar curvature formula yields
\[
S_k(v)=-6\frac{\Delta_k\sigma(v)}{\sigma(v)}=\frac{12}{d}.
\]

Thus, only the half corresponding to $\bar g$ vanishes at $v$, so a pointed isometry must preserve its orientation. It also preserves $f$, since the difference of the potentials has parallel gradient and both potentials vanish to first order at the fixed point. On the regular set, the simple Weyl eigenspace determines the complex structure of $\bar g$ up to sign, as in Proposition~\ref{prop:action}. Thus, an isometry between $g_u$ and $g_{u'}$ makes $\varphi_u^2g_u$ and $\varphi_{u'}^2g_u$ K\"ahler for the same complex structure. Their ratio is constant and equals one at $v$. Since $f$ is non-constant, $u=u'$.
\end{proof}

\subsection{Complete shrinkers on weighted blow-ups}\label{ss:orbifolds}

We return to $\lambda>0$ and drop \eqref{eq:norm}. To pass from one vertex to several, the normals must lie in a common lattice.

On a compact toric conformally K\"ahler orbifold, a non-constant soliton potential still cannot be of pencil type. The torus preserves $f$ and the harmonic form $\omega_k$ as in the closed case of Proposition~\ref{prop:action}. Its action is Hamiltonian since the weighted Bochner formula with $\Ric_g+\Hess_g f=\lambda g$ gives $H^1(M,\R)=0$.

The minimum principle applied to $\Delta_g S-\langle\dd f,\dd S\rangle_g=2\lambda S-2|\Ric_g|^2$ gives $S\ge0$, and integrating the trace of \eqref{eq:soliton} gives $S\not\equiv0$. Thus, Theorem~\ref{thm:C}(ii) is impossible. Otherwise $k$ would be scalar-flat by the K\"ahler formula for $W^+$, and integrating $-6\Delta_k(\sigma^{-1})=S\sigma^{-3}$ would give a contradiction.

In case (i), the affine identities extend by analyticity as in Section~\ref{sec:compact}, and the proof of Lemma~\ref{lem:ranges} applies in orbifold charts. The opposite K\"ahler form extends by Lemma~\ref{lem:kahler-extension}. In the moment coordinates \eqref{eq:oppositemoments}, the rectangle becomes a quadrilateral with no parallel sides, since the normals are proportional to $(1,-t)$ for the four distinct endpoints $t$. This labeled quadrilateral is monotone since $\lambda[\omega_g]=2\pi c_1^{\rm orb}$ for the opposite complex structure. By Remark~\ref{rem:hamiltonian}, $g$ admits a Hamiltonian $2$-form. The vertices lie in a lattice by \cite[Lemma~5.13]{LTF}. Thus, \cite[Proposition~1.6]{LTF} forces $g$ to be K\"ahler--Einstein, contradicting the non-constancy of $f$.

In the non-compact case only two finite corners remain. Their lattice indices may differ (Remark~\ref{rem:corners}). For the weighted blow-up in Theorem~\ref{thm:D}, we seek inward normals $e_1,e_2,w_1e_1+w_2e_2$ in the moment coordinates of $g$, where $e_1,e_2$ form a lattice basis.

\begin{proof}[Proof of Theorem~\ref{thm:D}]
In \eqref{eq:profiles}, take $\lambda=s^2$ and $a_0=p_0=0$, so that
\[
A(t)=\mathfrak p(t)=t(t+p_1),\qquad B(t)=b_0e^{t/2}-\mathfrak p(t).
\]
We look for $l<h<0$ with $B(l)=B(h)=0$ and let $(\xi,\eta)$ range over $(0,\infty)\times(l,h)$.

\emph{The lattice condition.} Let $e_0,e_1,e_2$ be the covectors in \eqref{eq:normals} at $\xi=0$, $\eta=l$, and $\eta=h$, respectively. The change to the opposite moment coordinates \eqref{eq:oppositemoments} reverses the inward normal at $\xi=0$ and preserves the other two, as we verify below. Comparing coefficients of $\dd\tau$ and $\dd\sigma$, we find that $-e_0=w_1e_1+w_2e_2$ if and only if
\[
w_1=-\frac{hB'(l)}{p_1(h-l)},\qquad w_2=\frac{lB'(h)}{p_1(h-l)} .
\]
At a zero of $B$ we have $2B'(t)=t^2+(p_1-4)t-2p_1$. Put $\gamma=w_1+w_2-1$. Adding and subtracting the two equations, we obtain the equivalent system
\begin{equation}\label{eq:weights}
p_1=\frac{lh}{2\gamma},\qquad
w_2-w_1=\frac{lh+(\gamma-1)(l+h)-8\gamma}{h-l}.
\end{equation}

\emph{Solving the system.} With this $p_1$, we have $2\gamma\,\mathfrak p(l)=l^2(h+2\gamma)$ and $2\gamma\,\mathfrak p(h)=h^2(l+2\gamma)$. Hence, $B(l)=B(h)=0$ for some $b_0$ if and only if
\[
\mathfrak q(l)=\mathfrak q(h),\qquad \mathfrak q(t)=-\frac{t+2\gamma}{t^2}\,e^{t/2}.
\]
On $(-\infty,-2\gamma)$, the function $\mathfrak q$ is positive and tends to zero at both ends. Since
\[
\frac{\mathfrak q'(t)}{\mathfrak q(t)}=\frac{t^2+2(\gamma-1)t-8\gamma}{2t(t+2\gamma)},
\]
and the numerator equals $-4\gamma<0$ at $t=-2\gamma$, $\mathfrak q$ has a unique critical point $t_*$ there, which is a non-degenerate maximum. Thus, for each $h\in(t_*,-2\gamma)$ there is a unique $l<t_*$ with $\mathfrak q(l)=\mathfrak q(h)$, and it depends continuously on $h$.

As $h\to-2\gamma$, we have $l\to-\infty$, and the last quotient in \eqref{eq:weights} tends to $\gamma+1=w_1+w_2$. As $h\to t_*$, we have $l\to t_*$ and, by non-degeneracy, $l+h-2t_*=O((h-l)^2)$. Since $4lh=(l+h)^2-(h-l)^2$ and the numerator vanishes at $l=h=t_*$, it is $O((h-l)^2)$. Thus, the quotient tends to zero. By continuity and $0<w_2-w_1<w_1+w_2$, \eqref{eq:weights} has a solution.

\emph{The metric.} Since $l<h<-2\gamma$, we have $l+p_1=l(h+2\gamma)/(2\gamma)>0$. On $(-p_1,0)$, the function $-\mathfrak p(t)e^{-t/2}$ is positive and vanishes at both ends. Its derivative has the sign of $t^2+(p_1-4)t-2p_1$, which equals $2p_1$ at $-p_1$ and $-2p_1$ at $0$. Hence, it has a single critical point. As it takes the same value $-b_0$ at $l$ and $h$, we have $B>0$ on $(l,h)$ with simple zeros at the endpoints. Clearly, $A>0$ on $(0,\infty)$.

Choose the lattice generated by $e_1,e_2$. Since the weights are coprime, $-e_0=w_1e_1+w_2e_2$ is primitive. The adjacent normals generate sublattices of indices $w_2$ at $(0,l)$ and $w_1$ at $(0,h)$. Collapse the circle generated by each inward normal along its edge, with the full torus collapsing at the two corners. As in the proof of Theorem~\ref{thm:vertex}, \eqref{eq:ortho} solves the soliton equation with $f=(\xi+\eta)/2$. At a corner $(0,d)$, $d=l,h$, the labeled defining functions in the $(\tau,\sigma)$-plane are
\[
\ell_\xi=\frac{\sigma\,\xi}{s A'(0)},\qquad
\ell_\eta=\frac{\sigma(\eta-d)}{s B'(d)} .
\]
Indeed, their differentials are the covectors \eqref{eq:normals}. As in \eqref{eq:edges}--\eqref{eq:vertexU}, the simple zeros give precisely the logarithmic terms for these defining functions. Along each open edge, the other profile remains positive, so the tangential metric is non-degenerate by \eqref{eq:ortho}. Thus, $k$ extends smoothly in the orbifold charts at the corners and along the edges. Since $\sigma=2s/(\xi-\eta)>0$ at every finite point, $g$ and $f$ extend as well. The estimate $(\xi-\eta)/A\ge1/(\xi+p_1)$ puts the end $\xi\to\infty$ at infinite distance.

By Lemmas~\ref{lem:kahler-extension} and~\ref{lem:opposite}, $g$ is K\"ahler for the opposite orientation. In the moment coordinates $(\tau,\sigma)$ of $k$, the levels of $f=\tau/\sigma$ form a pencil through the origin. In the basis $e_1,e_2$, translate and rescale $\mu$ by setting
\[
1+z_1=\frac{(\xi-l)(\eta-l)}{2B'(l)},\qquad
1+z_2=\frac{(\xi-h)(\eta-h)}{2B'(h)} .
\]
Then $\dd z_i=s^2\langle e_i,\dd\mu\rangle$ and $1+w_1z_1+w_2z_2=-\xi\eta/(2p_1)$. Thus, the moment polyhedron in these coordinates is
\[
z_1\ge-1,\qquad z_2\ge-1,\qquad w_1z_1+w_2z_2\ge-1 .
\]
Indeed, these inequalities say that the monic quadratic with roots $\xi,\eta$ is non-negative at $l$ and non-positive at $h$ and $0$, placing one root in $[l,h]$ and the other in $[0,\infty)$.

Since $b_0<0$, \eqref{eq:S} gives $S=-s^2 b_0 e^{\eta/2}/(\xi-\eta)$, bounded with a unique maximum at $(0,h)$. In particular, $g$ is non-rigid. By \cite[Corollary~4.3 and Theorems~2.33--2.34]{LiZhang}, the normal fan of this polyhedron determines the complex toric orbifold. Its rays are generated by $e_1,e_2$ and $w_1e_1+w_2e_2$, giving the weighted blow-up.

At $(0,h)$, $f$ increases along one edge and decreases along the other. As in Example~\ref{ex:taubnut}, $\Hess_g f=\lambda g-\Ric_g$ has signature $(2,2)$. The same isotropy argument on a uniformizing chart bounds the dimension of $\Isom_0(M,g)$ by two, since the local group is finite. Hence $\Isom_0(M,g)=T^2$.
\end{proof}

\subsection{Further questions}\label{ss:further}

\emph{Weighted blow-downs.}
For weights $(1,m)$ with $m\ge2$, the only singularity of the weighted blow-up is of type $A_{m-1}$. It is natural to ask whether the shrinker of Theorem~\ref{thm:D} plays the same role under the K\"ahler--Ricci flow as FIK does for the ordinary blow-up \cite{CHL,CCD}.

\begin{question}\label{q:blowdown}
Suppose a volume-noncollapsing K\"ahler--Ricci flow on a compact K\"ahler orbifold surface contracts a single curve to a smooth point by a weighted blow-down of type $(1,m)$ at its first finite singular time. Without any symmetry assumption, is the singularity of Type~I with the soliton of Theorem~\ref{thm:D} as the unique tangent flow at the orbifold point?
\end{question}

\emph{Pencils in higher dimensions.}
The distinction between parallel levels and pencils persists in real dimension $2n$. On a convex moment chart with $f,\sigma$ torus invariant and $\dd f\ne0$, the anti-invariant equation becomes
\[
D^2(\sigma f)=(f-2n+2)D^2\sigma .
\]
As in the proof of Theorem~\ref{thm:lines}, every vector in $\ker\dd f_p\cap\ker\dd\sigma_p$ at a point $p$ extends to a constant field annihilating both functions. Passing to the quotient leaves one or two variables. In the first case the levels lie in parallel hyperplanes. In the second, the projected differentials at $p$ are independent, and the two-dimensional argument gives a pencil. Its lifts are hyperplanes through a common affine subspace of codimension two.

\begin{question}\label{q:pencil}
Let $g=\sigma^{-2}k$ be a toric conformally K\"ahler GRS of real dimension $2n\ge6$ on a connected moment domain, with $f,\sigma$ torus invariant. If $\lambda\ne0$, $f$ is non-constant, and the soliton is of pencil type, must $f$ be leafwise transnormal?
\end{question}

Orthotoric K\"ahler metrics exist in every even dimension \cite[\S3.4]{ACGH}. An affirmative answer would mean that, for $\lambda\ne0$, variation of $|df|_g^2$ along a leaf of a pencil is peculiar to dimension four.

\emph{Symmetry enhancement in dimension six.}
The global question is whether the K\"ahler conclusion of Theorem~\ref{thm:A} persists in higher dimensions. In the compact case, once $g$ is K\"ahler for some complex structure and $\sigma$ is non-constant, the pair $g,k$ comes from the Calabi ansatz for $n\ge3$ by \cite[Theorem~1.1]{MMP}. This suggests the following analogue of Theorem~\ref{thm:A}.

\begin{conjecture}\label{conj:six}
Let $(M^6,g,f)$ be a complete, simply connected, irreducible, non-rigid GSRS admitting an effective isometric $T^3$-action. Suppose that $g=\sigma^{-2}k$, where $k$ is K\"ahler and $\sigma$ is non-constant. Then $g$ is K\"ahler with respect to some complex structure and $\Isom_0(M,g)$ acts with cohomogeneity one.
\end{conjecture}

The cohomogeneity one examples on negative line bundles over homogeneous K\"ahler--Einstein surfaces and their projective compactifications illustrate the conjecture \cite{Cao96,DW,FIK,Koiso}. On the principal part, write the K\"ahler form as $t\omega_B+\dd t\wedge\theta$, where $\omega_B$ is the K\"ahler form of the base, $t>0$, and $\dd\theta=\omega_B$. Reversing the complex structure along the fibers gives the K\"ahler form
\[
t^{-1}\omega_B-t^{-2}\dd t\wedge\theta=\dd(t^{-1}\theta)
\]
for $t^{-2}g$. The new structure extends across the zero section and, in the compact case, across the section at infinity.

\textbf{Declaration of AI Usage:} Large language models (including Claude and ChatGPT) were used to synthesize ideas, particularly identifying \cite{FT} and extending its arguments to our setup. They also contributed to the analysis of Section~\ref{sec:model}, specifically in the proofs of Theorems \ref{thm:D} and \ref{thm:twogerms}. Finally, they were used as adversarial readers during the development of the manuscript.

\end{document}